\documentclass[a4paper]{amsart}
\usepackage{amsmath, amsthm, amsfonts, amscd, amssymb, MnSymbol}
\usepackage{xcolor}
\usepackage{enumitem}
\usepackage{tikz-cd}
\usepackage{hyperref}
\usepackage[normalem]{ulem}
\usepackage{leftindex}

\newtheorem{thm}{Theorem}[section]
\newtheorem{cor}[thm]{Corollary}
\newtheorem{defn}[thm]{Definition}
\newtheorem{lem}[thm]{Lemma}
\newtheorem{prop}[thm]{Proposition}

{\theoremstyle{remark}}
\newtheorem{rmk}[thm]{Remark}

\numberwithin{equation}{section}

\usepackage{biblatex}
\newcommand{\Ker}{\operatorname{Ker}} 
\newcommand{\Img}{\operatorname{Im}}
 
\newcommand{\id}{\operatorname{id}}

\newcommand{\Span}{\operatorname{Span}}
\newcommand{\Spec}{\operatorname{Spec}}
\newcommand{\End}{\operatorname{End}}
\newcommand{\Irr}{\operatorname{Irr}}
\newcommand{\TopIrr}{\operatorname{TopIrr}}
\newcommand{\Inv}{\operatorname{Inv}}

\newcommand{\Prim}{\operatorname{Prim}}

\newcommand{\Wd}{\operatorname{wd}}
\newcommand{\Adm}{\operatorname{Adm}}
\newcommand{\rk}{\operatorname{rk}}
\newcommand{\Specrk}{\operatorname{Spec-rk}}
\newcommand{\ISP}{\mathrm{ISP}}
\newcommand{\Hilb}{\mathrm{Hilb}}

\newcommand{\BISP}{\mathrm{BISP}}

\newcommand{\Nbb}{\mathbb N}
\newcommand{\Cbb}{\mathbb C}
\newcommand{\Zbb}{\mathbb Z}

\newcommand{\Tbb}{\mathbb{T}}

\newcommand{\Bcal}{\mathcal{B}}

\newcommand{\Dcal}{\mathcal{D}}

\newcommand{\Hcal}{\mathcal{H}}

\newcommand{\Mcal}{\mathcal{M}}

\newcommand{\Ocal}{\mathcal{O}}

\newcommand{\Xfrak}{\mathfrak{X}}

\newcommand{\wrm}{\mathrm{w}}

\DeclareRobustCommand\longtwoheadrightarrow
     {\relbar\joinrel\twoheadrightarrow}

\begin{document}

\title[Irreducible representations of \texorpdfstring{$\Ocal(SL_{\MakeLowercase{q}}(2,\MakeLowercase{k}))$}{O(SLq(2,k))}]{Irreducible representations of \texorpdfstring{$\Ocal(SL_{\MakeLowercase{q}}(2,\MakeLowercase{k}))$}{O(SLq(2,k))}}

\author{Heon Lee}
\address{School of Mathematics and Statistics \\
         University of Glasgow \\
         University Place \\
         Glasgow G12 8QQ \\
         United Kingdom 
}
\email{heon.lee.math@gmail.com}


\begin{abstract}
We classify the algebraically irreducible representations of the quantized coordinate algebra $\Ocal(SL_q(2,k))$ for an algebraically closed field $k$ and a deformation parameter $q\in k^\times$ that is not a root of unity. By identifying the quotients by non-maximal primitive ideals with generalized Weyl algebras over $k[z]$ of the type studied by Bavula and Bavula--van Oystaeyen, we classify their faithful simple modules, distinguishing between weight modules, on which $z$ acts diagonally, and torsion-free modules, on which $z$ has no eigenvectors.
Over $\Cbb$, for $|q|\neq 1$, we also classify the topologically irreducible representations by bounded operators on Banach spaces, up to bounded equivalence. Every such representation with a non-maximal primitive kernel arises as a Banach space completion of one of two canonical simple weight modules associated with that kernel. Representations with non-primitive prime kernels are described in terms of counterexamples to the bi-invariant subspace problem.
To illustrate the relationship between the two notions of irreducibility, we exhibit two torsion-free simple modules with the same annihilator: one admits a topologically irreducible Hilbert space completion, whereas the other admits no Banach space completion on which the algebra acts by bounded operators.
\end{abstract}

\maketitle

\section{Introduction}

The classification of irreducible representations is a fundamental problem in the study of an algebra. Representations provide a concrete means of studying the structure of an abstract algebra by realizing its elements as linear operators on vector spaces, and irreducible representations serve as the basic objects for understanding more general representations. In the analytic setting, a corresponding problem of fundamental importance is the classification of topologically irreducible representations of a complex algebra by bounded linear operators on Banach spaces.

Despite the fundamental nature of these problems, obtaining a complete and explicit classification of irreducible representations is often a formidable task, even for noncommutative algebras with relatively simple defining relations. Moreover, the algebraic and topological classification problems are of a substantially different nature: a complete understanding of the algebraically irreducible representations of an algebra does not, in general, yield a classification of its topologically irreducible representations.

In this paper we consider the quantized coordinate algebra
\[
\Ocal=\Ocal(SL_q(2,k)),
\]
where $k$ is algebraically closed and $q\in k^\times$ is not a root of unity. Our main results classify its algebraically irreducible representations up to algebraic equivalence and, under the conditions $k = \Cbb$ and $|q| \neq 1$, its topologically irreducible representations up to bounded equivalence.

The algebra $\Ocal$ is generated by the quantum matrix entries $a,b,c,d$, subject to the quantum determinant relation $ad-qbc=1$ and certain commutation relations, which we recall in Definition~\ref{defn:O(SLq(2,C))}. As a deformation of the algebra of regular functions on the rank-one semisimple algebraic group $SL(2,k)$, it constitutes one of the most fundamental examples of a quantum coordinate Hopf algebra, providing a natural setting in which to explore how algebraic and geometric structures associated with classical groups are transformed under quantization.
Its realization as the Hopf algebra of matrix coefficients of finite-dimensional type-$1$ representations of the quantized universal enveloping algebra $U_q(\mathfrak{sl}(2,k))$ \cite[Section~3.10]{VoigtYuncken} establishes a close connection with the representation theory of semisimple Lie algebras.
The algebra is equally significant from the analytic perspective: for $k = \Cbb$ and real $q$ with $0<|q|<1$, it admits a Hopf $*$-algebra structure under which it becomes the polynomial algebra of the compact quantum group $SU_q(2)$, introduced in the foundational work of Woronowicz~\cite{Woronowicz1987}. The latter has served as a prominent example in the development of noncommutative differential geometry and spectral geometry, notably in Connes's study of cyclic cohomology and the local index formula~\cite{Connes2004}.
The significance of $\Ocal$ also extends to low-dimensional topology: its realization as the stated skein algebra of a bigon, up to a change of the deformation parameter, provides a topological interpretation of its Hopf algebra structure and gives rise to quantum group coactions on the stated skein algebras of surfaces \cite{CostantinoLe2022}. Thus, despite its relatively simple presentation, $\Ocal$ occupies a natural position at the intersection of noncommutative algebra, representation theory, noncommutative geometry, and low-dimensional topology.

From the representation-theoretic perspective, the passage from the classical coordinate algebra to its quantum deformation gives rise to a substantially richer picture. Indeed, when $q=1$, a case excluded by our standing hypotheses, the algebra becomes $\Ocal(SL(2,k))$, the algebra of regular functions on the affine algebraic variety $SL(2,k)$. By the weak Nullstellensatz, its irreducible representations are, up to equivalence, precisely the one-dimensional representations given by evaluation at points of $SL(2,k)$, and its primitive spectrum is naturally identified with $SL(2,k)$ equipped with the Zariski topology. When $q$ is not a root of unity, by contrast, characters no longer exhaust the irreducible representations, and a single primitive ideal may occur as the kernel of many mutually inequivalent infinite-dimensional irreducible representations. Thus, the classification of primitive ideals, which suffices to classify irreducible representations in the classical setting, constitutes only a first step towards the corresponding classification in the quantum setting.

The ideal-theoretic aspects of quantum coordinate algebras have been studied extensively. The foundational work of Hodges--Levasseur and Joseph led to a description of their prime and primitive spectra in terms of a finite stratification, now known as the Joseph stratification, indexed by pairs of elements of the Weyl group of the underlying semisimple algebraic group \cite{Hodges1993,Joseph1994,Joseph}. In the case of $\Ocal$, there are four Joseph strata, indexed by $W\times W$ with $W=\{e,w_0\}$, whose constituent prime and primitive ideals are recalled in Proposition~\ref{prop:primitive spectrum of O(SLq(2,C))}, following \cite[Examples~1.5 and~2.9]{Goodearl2003}. Over $\Cbb$, this stratification admits a remarkable geometric interpretation in terms of the standard Poisson structure on $SL(2,\Cbb)$. More precisely, the decomposition of $SL(2,\Cbb)$ into double Bruhat cells is the classical counterpart of the Joseph stratification, and there is a stratum-preserving Dixmier-type bijection between the symplectic leaves of $SL(2,\Cbb)$ and the primitive ideals of $\Ocal$ \cite[Theorem~4.6]{Yakimov2014}. While these results reveal a close relationship between the primitive spectrum of the quantum coordinate algebra and the Poisson geometry of its classical counterpart, they leave open the problem of classifying the irreducible representations associated with each primitive ideal.

The Joseph stratification is also of fundamental importance in the study of representations by bounded operators on Banach spaces. For quantized coordinate algebras of complex semisimple groups with deformation parameter $0<q<1$, it was recently shown in \cite{LeeVoigt2026} that no prime ideal belonging to an inhomogeneous Joseph stratum, namely, a stratum indexed by $(w_+,w_-)$ with $w_+\neq w_-$, can occur as the kernel of a representation by bounded operators on a Banach space. On the other hand, every primitive ideal belonging to a homogeneous Joseph stratum can be realized as the kernel of a topologically irreducible representation on a Hilbert space. In the particular case of $\Ocal$, the former assertion remains valid for complex deformation parameters satisfying $|q| \neq 1$, as follows from Theorem~\ref{thm:no bdd repn for (w0, e)} below. Nevertheless, the classification of topologically irreducible representations cannot be reduced to the study of algebraically irreducible representations associated with homogeneous strata. Indeed, the kernel of a topologically irreducible representation, although necessarily prime, need not be primitive in the algebraic sense. The distinction between algebraic and topological irreducibility is already significant for the commutative algebras $\Cbb[z]$ and $\Cbb[z,z^{-1}]$, for which the classification of topologically irreducible representations is closely related to the invariant subspace problem and its bi-invariant variant, respectively.

Beyond these results on the ideal structure, there have been several studies of the irreducible representations of quantum coordinate algebras themselves. From the operator-algebraic perspective, the classification of irreducible $*$-representations of the polynomial algebra of $SU_q(2)$ by Woronowicz was extended to more general compact quantum groups by Levendorski\u{\i} and Soibelman \cite{Woronowicz1987,Levendorskii1991,KorogodskiSoibelman}. From the algebraic perspective, Zhang--Zhang--Zhang \cite[Section~3.1 and Theorem~3.8]{ZhangZhangZhang2022} classified the non-character simple modules over $\Ocal(SL_q(2,\Cbb))$ on which the commutative subalgebra generated by $b$ and $c$ acts semisimply. The families of representations obtained therein correspond to the weight irreducible representations described in the present paper. The weight hypothesis, however, does not exhaust the possible actions of $\Ocal$: there also exist irreducible representations in which the relevant generators act without eigenvectors. The general theory of simple modules over generalized Weyl algebras, developed by Bavula and Bavula--van Oystaeyen \cite{bavula1992,Bavula1997a,BAVULA2004}, provides an effective means of treating these representations.

We apply this theory to the primitive quotients of $\Ocal$. For each non-maximal primitive ideal $P$, the quotient $\Ocal/P$ is a generalized Weyl algebra over a polynomial ring $k[z]$. By describing its faithful simple modules, both weight and torsion-free, we obtain the classification of all algebraically irreducible representations of $\Ocal$ up to equivalence (Theorem~\ref{thm:classification of irreps of O(SLq(2,C))}).

For $k=\Cbb$ and $|q|\neq 1$, Theorem~\ref{thm:classification of top-irreps} classifies the topologically irreducible bounded representations of $\Ocal$ on Banach spaces up to bounded equivalence, without requiring compatibility with an involution. For each non-maximal primitive ideal that occurs as a kernel, every such representation arises as a completion of one of two canonical simple weight modules. Representations with non-primitive kernels are instead described in terms of counterexamples to the bi-invariant subspace problem. In particular, $\Ocal$ admits faithful topologically irreducible bounded representations on Banach spaces, although it admits no faithful algebraically irreducible representation.

We close this introduction with a brief outline of the paper and a summary of notation and conventions. Section~\ref{sec:irreps} is devoted to the classification of algebraically irreducible representations and concludes with concrete realizations of torsion-free simple modules in terms of rational functions. In Section~\ref{sec:top-irreps}, we develop the structural theory of bounded representations, establish the classification of topologically irreducible representations, and examine various phenomena arising from Banach space completions. Finally, Section~\ref{sec:Algebraically and topologically irreducible representations} is concerned with the relationship between algebraic and topological irreducibility. In particular, we exhibit two torsion-free simple modules with the same annihilator, one of which admits a topologically irreducible Hilbert space completion, whereas the other admits no Banach space completion on which the algebra acts by bounded operators. These examples illustrate that the passage from algebraically irreducible representations to topologically irreducible representations via Banach space completions is far from straightforward.

Throughout the paper, we write $\Nbb=\{0,1,2,\ldots\}$. Unless otherwise stated, $k$ denotes an algebraically closed field and $q\in k^\times$ is not a root of unity. All vector spaces, algebras, and linear maps are over $k$, unless otherwise specified. All algebras and modules are assumed to be unital, and all modules are left modules unless explicitly stated otherwise. From Section~\ref{sec:top-irreps} onward, we specialize to $k=\Cbb$ and $0<|q|<1$, and all bounded representations are understood to act on complex Banach spaces by bounded operators.

\section*{Declaration of generative AI use}
The main mathematical results of this paper, namely, the classification of algebraically irreducible representations and that of topologically irreducible representations of $\Ocal$, together with their proofs, were developed by the author without the assistance of generative AI.

ChatGPT was used to assist the author in developing certain concrete realizations, examples, and counterexamples presented in Sections~\ref{sec:Appendix: Rational-function realization of torsion-free simple modules}, \ref{sec:Appendix: Counterexamples}, and~\ref{sec:Algebraically and topologically irreducible representations}.

Elsewhere in the paper, the use of ChatGPT was confined to assistance with academic writing, including grammatical corrections, proofreading, and stylistic refinement, as well as bibliographical searches.

The author has independently and carefully verified all mathematical statements and proofs developed with the assistance of ChatGPT and takes full responsibility for the mathematical correctness of the entire manuscript.

\section{Irreducible representations}\label{sec:irreps}

\subsection{Representations}

A \textit{representation} of a $k$-algebra $A$ is a unital $k$-algebra homomorphism $\pi:A\rightarrow\End_k(V)$, where $V$ is a vector space over $k$. We will frequently omit the representation symbol $\pi$ when $A$ acts on an element of $V$. For example, we write $av$ for $\pi(a)v$ if $a\in A$ and $v\in V$. The representation is called \textit{irreducible} if $V$ is nonzero and has no nontrivial subspace that is invariant under the action of $A$. We abbreviate `irreducible representation' to `irrep'. In this case, we also call $V$ a \textit{simple module over $A$} or \textit{simple $A$-module}. Two representations are called \textit{equivalent} if there is an invertible intertwiner between them. The resulting equivalence relation will be denoted by $\cong$. We use both $\widehat{A}$ and $\Irr(A)$ to denote the set of equivalence classes of irreps of $A$, depending on which one is more convenient.

For representations on Banach spaces by bounded operators, we take $k=\Cbb$. Given a complex Banach space $X$, we denote the algebra of bounded linear operators on $X$ by $\Bcal(X)$. A \textit{bounded representation} of an algebra $A$ is an algebra homomorphism $\pi:A\rightarrow\Bcal(X)$ for some Banach space $X$. Such a representation is called \textit{topologically irreducible} if $X$ is nonzero and has no nontrivial closed subspace that is invariant under the action of $A$. We abbreviate `topologically irreducible representation' to `top-irrep'. Two bounded representations are called \textit{boundedly equivalent} if there exists a bounded invertible intertwiner between them. The resulting equivalence relation will be denoted by $\cong_b$. Let $\TopIrr(A)$ be the set of bounded equivalence classes of top-irreps of $A$ on Banach spaces.

Whenever it is desirable to emphasize the distinction between algebraic and topological irreducibility, particularly in Section~\ref{sec:Algebraically and topologically irreducible representations}, we use the term \textit{algebraically irreducible representation}, abbreviated to `alg-irrep', in place of `irrep'.

\subsection{Primitive spectrum}

Throughout Section~\ref{sec:irreps}, let $k$ be an algebraically closed field and let $q\in k^\times$ be an element that is not a root of unity.

\begin{defn}\label{defn:O(SLq(2,C))}
    The \textbf{quantized algebra of functions on $SL(2,k)$}, denoted by $\Ocal(SL_q(2,k))$ or simply $\Ocal$, is the universal $k$-algebra generated by $a, b, c, d$ subject to the relations
\begin{gather}
    ab = q ba, \quad ac = q ca , \quad bc = cb, \quad bd = q db , \quad cd = q dc, \label{eq:defining relation for O(SLq(2,C))} \\
    ad - q bc = 1, \quad da - q^{-1} bc = 1. \nonumber
\end{gather}
\end{defn}
It is a basic fact that the elements of the set
\begin{equation}\label{eq:basis of O(SLq(2,C))}
\{a^n b^m c^j \mid n , m , j \in \Nbb \} \cup  \{d^n b^m c^j \mid n,m,j \in \Nbb, \, 1 \leq n \}
\end{equation}
form a $k$-linear basis of $\Ocal$.

In this section, we classify the irreps of the algebra $\Ocal$ up to equivalence. Recall that a proper ideal \(P \) of an algebra \(A\) is called \textit{prime} if, for any ideals \(I,J\subseteq A\),
\[
IJ\subseteq P
\quad\Longrightarrow\quad
I\subseteq P
\ \text{or}\
J\subseteq P.
\]
An ideal is called \textit{primitive} if it is the kernel of an irrep of \(A\). Every primitive ideal is prime. We write $ \Spec(A)$ and $ \Prim(A) $ for the sets of prime and primitive ideals of \(A\), respectively. Taking kernels gives a natural surjection
\[
\widehat{A}
\longtwoheadrightarrow
\Prim(A),
\qquad
[\pi]\longmapsto\Ker(\pi).
\]
Consequently, the classification of the irreps of \(A\) naturally divides into two steps: first, determine the primitive spectrum \(\Prim(A)\); then, for each \(P\in\Prim(A)\), classify the faithful irreps of the quotient \( A / P \).

The prime spectrum of \(\Ocal\) admits the \textit{Joseph stratification} (cf.~\cite{Joseph})
\[
\Spec( \Ocal )
=
\coprod_{\wrm \in W \times W} \Spec_{\wrm}( \Ocal ),
\]
where $W=\{e,w_0\}$ is the Weyl group of the split algebraic group $SL_2$ over $k$.

The strata can be described explicitly. Define ideals of \( \Ocal \) by
\[
I_{(e,e)}=(b,c),\qquad
I_{(w_0,e)}=(b),\qquad
I_{(e,w_0)}=(c),\qquad
I_{(w_0,w_0)}=0,
\]
where \((\cdot)\) denotes the two-sided ideal generated by the
elements appearing in parentheses. Define subsets of
\( \Ocal \) by
\begin{align*}
E_{(e,e)}
&=
\{\lambda a^m d^n
  \mid
  \lambda\in k^\times,\ m,n\in\Nbb\},
\\
E_{(w_0,e)}
&=
\{\lambda c^m d^n
  \mid
  \lambda\in k^\times,\ m,n\in\Nbb\},
\\
E_{(e,w_0)}
&=
\{\lambda a^m b^n
  \mid
  \lambda\in k^\times,\ m,n\in\Nbb\},
\\
E_{(w_0,w_0)}
&=
\{\lambda c^m b^n
  \mid
  \lambda\in k^\times,\ m,n\in\Nbb\}.
\end{align*}

For \(\wrm\in W\times W\), let $\overline{E}_{\wrm} \subseteq \Ocal/I_{\wrm}$ denote the image of the set $E_\wrm$ under the quotient map.
The corresponding Joseph stratum is
\begin{equation}\label{eq:Joseph stratum}
\Spec_{\wrm}( \Ocal )
=
\left\{
P\in\Spec( \Ocal( SL_q ( 2,k ) ) )
\;\middle|\;
I_{\wrm}\subseteq P,\ 
\bigl(P/I_{\wrm}\bigr)\cap
\overline{E}_{\wrm}
=
\varnothing
\right\}.
\end{equation}

Since every primitive ideal is prime, the Joseph stratification of
\(\Spec( \Ocal )\) induces a stratification
\[
\Prim( \Ocal )
=
\coprod_{\wrm\in W\times W}\Prim_{\wrm}( \Ocal ),
\]
where $\Prim_{\wrm}(\Ocal):=\Prim(\Ocal)\cap\Spec_{\wrm}(\Ocal)$.

For \(\zeta\in k^\times\), set
\[
\mathfrak m^\zeta
=
(a-\zeta,b,c,d-\zeta^{-1}),
\qquad
P^+=(b),
\qquad
P^-=(c),
\qquad
P^\zeta=(b+q\zeta c).
\]

\begin{prop}\label{prop:primitive spectrum of O(SLq(2,C))}
The Joseph strata of the prime spectrum of \(\Ocal\) are
\begin{align}
\Spec_{(e,e)}(\Ocal)
&=
\{\mathfrak m^\zeta
  \mid
  \zeta\in k^\times\}
\coprod
\big\{(b,c) \big\},
\label{eq:prime Joseph strata for O(SLq(2,C))}
\\
\Spec_{(w_0,e)}(\Ocal)
&=
\{P^+\},
\nonumber
\\
\Spec_{(e,w_0)}(\Ocal)
&=
\{P^-\},
\nonumber
\\
\Spec_{(w_0,w_0)}(\Ocal)
&=
\{P^\zeta
  \mid
  \zeta\in k^\times\}
\coprod
\{0\}.
\nonumber
\end{align}

Among the prime ideals displayed above, precisely \((b,c)\) and \(0\)
are not primitive. Consequently, the induced strata of the primitive
spectrum are
\begin{align}
\Prim_{(e,e)}(\Ocal)
&=
\{\mathfrak m^\zeta
  \mid
  \zeta\in k^\times\},
\label{eq:Joseph strata for O(SLq(2,C))}
\\
\Prim_{(w_0,e)}(\Ocal)
&=
\{P^+\},
\nonumber
\\
\Prim_{(e,w_0)}(\Ocal)
&=
\{P^-\},
\nonumber
\\
\Prim_{(w_0,w_0)}(\Ocal)
&=
\{P^\zeta
  \mid
  \zeta\in k^\times\}.
\nonumber
\end{align}
\end{prop}

\begin{proof}
See \cite[Examples~1.5 and~2.9]{Goodearl2003}.
\end{proof}

Now, we classify the faithful irreps of $\Ocal/P$ for each primitive ideal $P \subseteq \Ocal$, thereby completing the classification.

The following result will be useful in this process. It is a consequence of the displayed strata.

\begin{prop}\label{prop:primitive ideals are maximal in each stratum}
Let $\wrm \in W \times W$. If $J, J' \in \Prim_\wrm(\Ocal)$ and $J \subseteq J'$, then $J = J'$.
\end{prop}

\subsection{The \texorpdfstring{$q$}{q}-GWAs}

We note first that for $\zeta \in k^\times$, the character $\epsilon^\zeta : \Ocal \rightarrow k$ defined by
\begin{equation}\label{eq:characters of O(SLq(2,C))}
\epsilon^\zeta : \begin{pmatrix} a & b \\ c & d \end{pmatrix} \longmapsto \begin{pmatrix} \zeta & 0 \\ 0 & \zeta^{-1} \end{pmatrix}
\end{equation}
is the unique irrep satisfying $\Ker \epsilon^\zeta = \mathfrak{m}^\zeta$.

In order to discuss irreps associated with the other strata, we introduce the notion of generalized Weyl algebra of type $q$ ($q$-GWA); see \cite{bavula1992} for a more general notion. Let $k[z]$ be the polynomial algebra in one variable and let $\sigma : k[z] \rightarrow k[z] $ be the unique automorphism determined by
\[
\sigma(z) = q z.
\]

\begin{defn}\label{defn:q-GWA}
Let $f \in k[z]$. We denote by $A_f$ the ring extension of $k[z]$ generated by two indeterminates $X, Y$ subject to the relations
\[
YX = f, \quad XY = \sigma(f), \quad X g = \sigma(g) X , \quad Y g = \sigma^{-1} (g) Y, \qquad \forall g \in k[z].
\]
Alternatively, it is the universal algebra over $k$ generated by the three generators $X, \, Y, \, z$ subject to the relations
\[
YX = f, \quad XY = \sigma(f), \quad X z = qz X , \quad Y z = q^{-1} z Y.
\]
We call $A_f$ the \textbf{$q$-GWA associated with $f$}.
\end{defn}

Note that these are GWAs of the type considered in \cite[Section~6]{BAVULA2004}.

As $A_f$ contains $k[z]$ as a subalgebra, we can classify the irreps of $A_f$ according to the action of $k[z]$.

\begin{defn}\label{defn:weight and torsion free modules}
    Let $M$ be a simple $A_f$-module. We say that $M$ is \textbf{$k[z]$-weight} if it admits a linear basis consisting of eigenvectors for the action of $z$. Let $\widehat{A_f}(k[z]\textup{-weight})$ denote the set of equivalence classes of $k[z]$-weight irreps.

    On the other hand, if every nonzero element of $k[z]$ acts injectively on $M$, we say that $M$ is \textbf{$k[z]$-torsion-free}. Let $\widehat{A_f}(k[z]\textup{-torsion-free})$ denote the set of equivalence classes of $k[z]$-torsion-free irreps.
\end{defn}

\begin{prop}\label{prop:decomposition of irreps of q-GWA}
    The set $\widehat{A_f}$ admits the following decomposition:
    \[
    \widehat{A_f}
    =
    \widehat{A_f}(k[z]\textup{-weight})
    \coprod
    \widehat{A_f}(k[z]\textup{-torsion-free}).
    \]
\end{prop}

\begin{proof}
    Let $M$ be a simple $A_f$-module. Suppose first that $M$ contains an eigenvector
    $0 \neq v \in M$ for the action of $z$. Define
    \[
    M'
    =
    \Span_k\{X^n v,\,Y^n v \mid n \in \Nbb\}
    \subseteq M.
    \]
    Using the defining relations of $A_f$, one readily checks that each nonzero vector among $X^n v$ and $Y^n v$ is an eigenvector for the action of $z$. Moreover, the same relations show that $M'$ is an $A_f$-submodule of $M$. Since $M' \neq 0$ and $M$ is simple, we must have
    \[
    M=M'.
    \]
    Hence $M$ admits a linear basis consisting of eigenvectors of $z$, and is therefore $k[z]$-weight.

    Now suppose that $M$ contains no eigenvector for the action of $z$. Then, for every $\lambda \in k$, the operator $z-\lambda\id_M$ has trivial kernel and is therefore injective. However, since $k$ is algebraically closed, every nonzero element of $k[z]$ is a product of a scalar and factors of the form $(z-\lambda)$ for $\lambda \in k$. Consequently, every nonzero element of $k[z]$ acts injectively on $M$. Thus $M$ is $k[z]$-torsion-free.
\end{proof}

\begin{prop}\label{prop:the primitive rings are q-GWAs}
The quotients of $ \Ocal $ by the primitive ideals other than the ideals $\mathfrak{m}^\zeta$ are $ q $-GWAs. Specifically, 
\begin{enumerate}[label=\textup{(\alph*)}] 
\item The algebra
\[
A^\pm = \Ocal/P^\pm
\]
is a $ q $-GWA with $ X = a, Y = d $, and $ f = 1 $.
\item For any $ \zeta \in k^\times $, the algebra
\[
A^\zeta = \Ocal/P^\zeta
\]
is a $ q $-GWA with $ X = a, Y = d $, and $ f = 1 - \zeta c^2$.
\end{enumerate}
\end{prop}

\begin{proof}
Substituting $b = 0$ into the defining relations \eqref{eq:defining relation for O(SLq(2,C))} for $\Ocal$, we see $A^+$ is the universal algebra generated by $a$, $c$, $d$, subject to the relations
\[
ac = qca, \qquad cd = qdc, \qquad ad = da = 1.
\]
Similarly, $A^-$ is the universal algebra generated by $a$, $b$, $d$, subject to the relations
\[
ab = qba, \qquad bd = qdb, \qquad ad = da = 1.
\]
These are exactly the $q$-GWAs corresponding to $f = 1$.

For the second conclusion, fix $\zeta \in k^\times$ and substitute $b = - q \zeta c$ into \eqref{eq:defining relation for O(SLq(2,C))}. We see $A^\zeta$ is the universal algebra generated by $a$, $c$, $d$, subject to the relations
\[
ac = q ca , \qquad cd = q dc , \qquad da = 1 - \zeta c^2,
\qquad
ad = 1 - q^2 \zeta c^2 .
\]
This shows that $A^\zeta$ is a $q$-GWA with defining polynomial $f = 1-\zeta c^2 \in k[c]$.
\end{proof}

Note that, by \eqref{eq:basis of O(SLq(2,C))}, we have
\begin{align}\label{eq:linear basis for O(SLq(2,C))/P+-}
    A^+ &= \Span_k\{ a^m c^n \mid m \in \Zbb, \, n \in \Nbb \}, \\
    A^- &= \Span_k\{ a^m b^n \mid m \in \Zbb, \, n \in \Nbb \}, \nonumber
\end{align}
where the spanning sets are linear bases. Similarly, the algebra $A^\zeta$ admits the linear basis
\[
\{ a^m c^n \mid m \in \Nbb, \, n \in \Nbb \}
\cup
\{ d^m c^n \mid 1 \leq m \in \Nbb, \, n \in \Nbb \}.
\]
In particular, the subalgebras
\[
D^+ := k[c] \subseteq A^+, \quad D^- := k[b] \subseteq A^- , \quad D^\zeta := k[c] \subseteq A^\zeta
\]
are all isomorphic to $k[z]$.

According to Proposition~\ref{prop:decomposition of irreps of q-GWA}, the sets of equivalence classes of simple $A^\pm$ and $A^\zeta$-modules admit the following decompositions:
    \begin{align*}
    \widehat{A^\pm} &= \widehat{A^\pm} ( D^\pm\textup{-weight}) \coprod \widehat{A^\pm} (D^\pm\textup{-torsion-free}) \\
    \widehat{A^\zeta} &= \widehat{A^\zeta} (D^\zeta\textup{-weight}) \coprod \widehat{A^\zeta} (D^\zeta\textup{-torsion-free}) .
    \end{align*}

\subsection{Weight irreducible representations}

In this section, we focus on weight irreps of $\Ocal$.

Note that the sets $\widehat{A^\pm}\big( D^\pm\textup{-weight} \big)$ and $\widehat{A^\zeta}\big( D^\zeta\textup{-weight} \big)$ contain the characters in \eqref{eq:characters of O(SLq(2,C))}, namely, the simple modules on which both off-diagonal generators act as zero.

The following two theorems provide an explicit description of the non-character simple modules in $\widehat{A^\pm}\big( D^\pm\textup{-weight} \big)$ and $\widehat{A^\zeta}\big( D^\zeta\textup{-weight} \big)$.

Define a right $\Zbb$-action on $k^\times$ by
\[
u \cdot n = u q^n, \qquad u \in k^\times, \, n \in \Zbb.
\]
For $u \in k^\times$, we denote its orbit by
\[
u q^\Zbb = \{ u q^n \mid n \in \Zbb \}.
\]
The corresponding orbit space is denoted by
\[
k^\times / q^\Zbb = \{ u q^\Zbb \mid u \in k^\times \}.
\]

Let $\Dcal$ be an infinite-dimensional vector space with basis $\{ e_{n} \mid n \in \Zbb \}$. For $l \in \Zbb$, let $\Dcal^{+} _l \subseteq \Dcal$ be the subspace spanned by $\{ e_{n} \mid l \leq n \in \Zbb \}$, and $\Dcal^- _l \subseteq \Dcal$ be the subspace spanned by $\{e_{n} \mid l > n \in \Zbb \}$. Note that naturally,
\[
\Dcal = \Dcal^+ _l \oplus \Dcal^- _l.
\]

Define three linear operators $L, R, Q \in \End_k(\Dcal)$ by
\[
L e_n = e_{n-1}, \quad R e_n = e_{n+1}, \quad Q e_n = q^n e_n, \quad n \in \Zbb.
\]
On $\Dcal^{\pm} _l$, analogous operators are defined by the same formulas, which we denote by the same symbols $L, R, Q \in \End(\Dcal^{\pm} _l)$, with the understanding that
\[
L e_l = 0 \text{ in } \Dcal^+ _l \quad \text{and} \quad R e_{l-1} = 0 \text{ in } \Dcal^{-} _l.
\]

As $Q$ is diagonalizable on each of the above spaces, we seek representations of $\Ocal$ in which $b$ and $c$ act as scalar multiples of $Q$.

\begin{thm}\label{thm:irreps of O(SLq(2,C)) corresponding to inhomogeneous Joseph strata}
Let $u \in k^\times$. Define representations $\pi_u ^\pm : \Ocal \rightarrow \End(\Dcal)$ by
\begin{equation}\label{eq:irreps of O(SLq(2,C)) corresponding to inhomogeneous Joseph strata}
\pi_u ^+:
\begin{pmatrix}
    a & b \\ c & d
\end{pmatrix}
\longmapsto
\begin{pmatrix}
    L & 0 \\ uQ & R
\end{pmatrix}
\quad \text{and} \quad
\pi_u ^-:
\begin{pmatrix}
    a & b \\ c & d
\end{pmatrix}
\longmapsto
\begin{pmatrix}
    L & uQ \\ 0 & R
\end{pmatrix}.
\end{equation}

We have the following. 
\begin{enumerate}[label=\textup{(\alph*)}]
\item The representations $\pi^\pm _u$ are irreducible and satisfy
\[
\Ker(\pi_u^\pm) = P^\pm.
\]
In particular, $\pi_u ^\pm \in \widehat{A^\pm}(D^\pm\textup{-weight})$.

\item For $u, v \in k^\times$, we have $\pi^\pm _u \cong \pi^\pm _v$ if and only if $u = v q^j$ for some $j \in \Zbb$.
    
\item We have
\[
\widehat{A^\pm}\big( D^\pm\textup{-weight} \big) \setminus\{\textup{characters}\}
=
\{ \pi^\pm _u \mid u q^\Zbb \in k^\times / q^\Zbb \},
\]
where the representations on the right-hand side are mutually inequivalent.
\end{enumerate}
\end{thm}

\begin{proof}
(a) We set $u = 1$ for simplicity and write $\pi^\pm = \pi_1 ^\pm$. The proof for general $u$ is entirely analogous.

By applying $LR$, $RL$, $LQ$, and $QL$ to $e_n$ for $n \in \Zbb$, one easily verifies that
\[
LR = \id_\Dcal = RL , \qquad  LQ = q\, QL.
\]
Thus, the representations $\pi^\pm : \Ocal \rightarrow \End(\Dcal)$ defined by \eqref{eq:irreps of O(SLq(2,C)) corresponding to inhomogeneous Joseph strata} are well-defined and factor through representations of $\Ocal/P^\pm$, respectively.

Every vector in $\Dcal$ has finite support, and $Q$ has distinct eigenvalues $q^n$. Polynomial interpolation in $Q$ therefore extracts a basis vector $e_k$ ($k \in \Zbb$) from any nonzero $Q$-invariant subspace. Applying $L$ and $R$ to $e_k$ generates every basis vector. Thus $\pi^\pm$ is irreducible.

Now, by applying arbitrary linear combinations of the operators
\[
\{ L^m Q^n \mid m \in \Zbb, \, n \in \Nbb \}
\]
to each element of the basis $\{ e_k \mid k \in \Zbb \}$, one verifies that these operators are linearly independent. In view of \eqref{eq:linear basis for O(SLq(2,C))/P+-}, this establishes the faithfulness of the representations $\pi^\pm$ when regarded as representations of $\Ocal / P^\pm$, and hence $ \Ker(\pi^\pm) = P^\pm $.

(b) Let $u,v \in k^\times$ satisfy $\pi^\pm _u \cong \pi^\pm _v$. If $u \neq v q^j$ for all $ j \in \Zbb$, then the operators $\pi^+ _u (c)$ and $\pi^+ _v (c)$ (respectively, $\pi^- _u (b)$ and $\pi^- _v (b)$) have different sets of eigenvalues. Hence, $\pi^\pm _u \not\cong \pi_v ^\pm$.

Conversely, if $u = v q^j$ for some $j \in \Zbb$, then the linear map
\[
R^j : \Dcal \ni e_n \longmapsto e_{n+j} \in \Dcal
\]
implements an equivalence between $\pi^\pm _u$ and $\pi^\pm _v$.

(c) Let $\pi \in \widehat{A^+} ( D^+\textup{-weight})$ be a non-character representation. Since $ \pi $ is not a character, $ \pi(c) \neq 0 $. Moreover, as $\pi$ is $D^+$-weight, there exist $0 \neq e_0 \in V$ and $u \in k$ such that
\[
\pi(c) e_0 = u e_0.
\]
If $u = 0$, then $\Ker \pi(c) \neq 0$, which is an invariant subspace, as follows from the commutation relations. Since $\pi$ is irreducible, this would imply $\Ker \pi(c) = V$, which contradicts $\pi(c) \neq 0$. Thus, we conclude that $ u \neq 0$.

Define \(e_n = \pi(a)^{-n} e_0\) for \(n \in \Zbb\). These vectors are nonzero since $\pi(a)$ is invertible.
By the relation $ca^{-1} = q a^{-1} c$, we obtain
\[
\pi(c) e_n = u q^n e_n, \qquad n \in \Zbb.
\]
Hence, the vectors $\{ e_n \mid n \in \Zbb \}$ are linearly independent. Moreover, irreducibility of $\pi$ implies that
\[
V = \Span_k \{ e_n \mid n \in \Zbb \}.
\]
We therefore see that the actions of $\pi(a)$ and $\pi(c)$ on $V$ coincide with those of $\pi^+ _u (a)$ and $\pi^+ _u(c)$ on $\Dcal$, respectively. This implies $\pi \cong \pi^+ _u$.

The proof for $\pi \in \widehat{A^-}(D^-\textup{-weight})$ is analogous.
\end{proof}

Next, we turn to $ \widehat{A^\zeta} ( D^\zeta\textup{-weight} ) $ for $\zeta \in k^\times $. Let $ u \in k^\times $.
\begin{itemize}[leftmargin=10pt, itemindent=1em]
\item If $u^2 \neq \zeta^{-1} q^{-2l}$ for all $l \in \Zbb$, define a representation $\pi_{\zeta,u} : \Ocal \rightarrow \End (\Dcal)$ by
\[
\pi_{\zeta,u}: 
\begin{pmatrix}
a & b \\ 
c & d
\end{pmatrix}
\longmapsto
\begin{pmatrix}
L & -q \zeta u Q \\ u Q & ( 1- \zeta u^2 Q^2 ) R
\end{pmatrix}.
\]
\item If $u^2 = \zeta^{-1} q^{-2l}$ for some $l \in \Zbb$, define representations $\pi ^\pm _{\zeta ,u} : \Ocal \rightarrow \End (\Dcal^{\pm} _l) $ by
\[
\pi^\pm _{\zeta, u}: 
\begin{pmatrix}
a & b \\ c & d
\end{pmatrix}
\longmapsto 
\begin{pmatrix}
L & -q \zeta u Q \\
u Q & (1- \zeta u^2 Q^{ 2} ) R
\end{pmatrix}
=
\begin{pmatrix}
L & -q \zeta u Q \\
u Q & (1- q^{-2l} Q^{ 2} ) R
\end{pmatrix}
.
\]
\end{itemize}
Using the commutation relations $LQ = q QL$ and $QR = q RQ$, it is straightforward to verify that the four operators in each displayed matrix satisfy the defining relations of $\Ocal$.

\begin{thm}\label{thm:irreps of O(SLq(2,C)) corresponding to homogeneous Joseph strata}
With the notation above, we have the following. 
\begin{enumerate}[label=\textup{(\alph*)}]
\item Every representation $ \pi_{\zeta, u} $ or $ \pi^\pm_{\zeta, u} $ defined above is irreducible and has kernel $P^\zeta$.
In particular, $\pi_{\zeta,u} , \, \pi^\pm _{\zeta ,u} \in \widehat{A^\zeta} ( D^\zeta\textup{-weight} )$.

\item For $u, v \in k^\times$, we have $\pi_{\zeta,u} \cong \pi_{\zeta, v}$ (respectively, $\pi ^\pm _{\zeta,u} \cong \pi^\pm _{\zeta, v}$) if and only if $u = v q^j$ for some $j \in \Zbb$.
    
\item The three representations $\pi_{\zeta , u}$, $\pi^+ _{\zeta ,v}$, and $\pi^- _{\zeta,w}$, are mutually inequivalent for all $u, v, w $ for which they are defined.

\item For $ \zeta = \eta^2 \in k^\times $, we have
\begin{align*}
\widehat{A^{\zeta}} (D^{\zeta}\textup{-weight}) \setminus \{ \textup{characters} \} = \big\{ \pi _{\zeta ,u} \mid  uq^\Zbb \in ( k^\times/q^\Zbb ) \setminus \{ \pm \eta^{-1} q^\Zbb \} \big\} \\
\coprod \big\{ \pi^+ _{\zeta , \eta^{-1}} ,\, \pi^+ _{\zeta , - \eta^{-1}} \big\} \coprod \big\{ \pi^- _{\zeta , \eta^{-1}} , \, \pi^- _{\zeta, -\eta^{-1}}\big\},
\end{align*}
where the representations on the right-hand side are mutually inequivalent.
When $k$ has characteristic $2$, $\eta^{-1}=-\eta^{-1}$, so each of the last two sets is then a singleton.
\end{enumerate} 
\end{thm}

\begin{proof}
(a) By definition, the kernels of the representations $ \pi_{\zeta, u} $ and $ \pi^\pm_{\zeta, u} $ contain $P^\zeta$. Therefore, they induce well-defined representations of $\Ocal/P^\zeta$. The irreducibility of each of these representations is proved analogously to the proof of part~(a) of Theorem~\ref{thm:irreps of O(SLq(2,C)) corresponding to inhomogeneous Joseph strata}.

Let us show that $P^\zeta$ equals the kernel of each of these representations. Let $\pi$ denote either $\pi_{\zeta,u}$ or $\pi^\pm _{\zeta , u}$. Since $\pi$ is irreducible, we have
\[
\Ker(\pi) \in \Prim(\Ocal).
\]
Note that $ I_{(w_0,w_0)} = 0 \subseteq \Ker (\pi) $ and, since $ Q $ is invertible on $\Dcal$ and $\Dcal^\pm _l$, we have
\[
\pi(c^m b^n) = (-q \zeta )^n (uQ)^{m+n} \neq 0 \quad \text{for all} \quad m, n \in \Nbb.
\]
By \eqref{eq:Joseph stratum}, this implies
\[
\Ker(\pi) \in \Prim_{(w_0, w_0)} (\Ocal(SL_q (2,k))).
\]
Proposition~\ref{prop:primitive ideals are maximal in each stratum}, together with the inclusion $ P^\zeta \subseteq \Ker(\pi) $, therefore implies that $ \Ker(\pi) = P^\zeta $.

(b) The case $\pi_{\zeta ,u} \cong \pi_{\zeta ,v}$ is proved analogously to part~(b) of Theorem~\ref{thm:irreps of O(SLq(2,C)) corresponding to inhomogeneous Joseph strata}. For $u^2 = \zeta^{-1} q^{-2l}$ with $l \in \Zbb$, if $u = v q^j$ for some $j \in \Zbb$, then $ v^2 = \zeta^{-1} q^{- 2(j + l)} $ and the linear isomorphism
\[
U_j : \Dcal^\pm _{l} \ni e_n \longmapsto e_{n+j} \in \Dcal^\pm _{l+j}
\]
implements an equivalence between $\pi^\pm _{\zeta ,u}$ and $\pi^\pm _{\zeta , v}$. For the converse, as in the proof of part~(b) of Theorem~\ref{thm:irreps of O(SLq(2,C)) corresponding to inhomogeneous Joseph strata}, we again compare the eigenvalue sets of $\pi^\pm _{\zeta, u} (c)$ and $\pi^\pm _{\zeta ,v} (c)$ for $u, v \in k^\times$ with $u \neq v q^j$ for all $j \in \Zbb$.

(c) In $\pi_{\zeta,u}$ both $a$ and $d$ act injectively. In $\pi^+_{\zeta,v}$ $a$ has a nonzero kernel, but $d$ acts injectively since $q$ is not a root of unity. In $\pi^-_{\zeta,w}$ $a$ acts injectively, but $d$ has a nonzero kernel. These kernel properties distinguish the three families.

(d) Let $\pi \in \widehat{A^\zeta}(D^\zeta\textup{-weight}) $ be a non-character representation. By assumption, $\pi(c) \neq 0$ and there exist $0 \neq e_0 \in V$ and $u \in k$ such that
\[
\pi(c) e_0 = u e_0.
\]
Again, the invariance of $\Ker \pi(c)$ and the irreducibility of $\pi$ imply that $u \neq 0$.

Suppose first that $\pi(a)^{n} e_0 \neq 0$ and $\pi(d)^n e_0 \neq 0$ for all $n \in \Nbb$. Then, we may define
\[
e_{-n} = \pi(a)^n e_0 , \quad e_n = \pi(d)^n e_0, \qquad n \in \Nbb.
\]
The commutation relations $c a = q^{-1} ac$ and  $c d = q d c$ then imply
\[
\pi(c) e_{n} = uq^{n} e_n , \qquad n \in \Zbb.
\]
Therefore, the vectors $\{ e_n \mid n \in \Zbb \}$ are linearly independent.
Moreover, the relations $a d = 1- q^2 \zeta c^2$ and $da = 1 -\zeta c^2$ ensure that $\Span_k \{ e_n \mid n \in \Zbb \} \subseteq V$ is an invariant subspace. Hence, irreducibility yields
\[
V = \Span_k \{ e_n \mid n \in \Zbb \}.
\]

Now, if $ u^2 = \zeta^{-1} q^{-2l} $ for some $ 1 \leq l \in \Nbb $, then
\[
\pi(a) e_l = \pi(a) \pi(d) e_{l-1} = \pi( 1 - q^2 \zeta c^2 ) e_{l-1} = \pi( 1 - q^2 \zeta u^2 q^{2(l-1)} ) e_{l-1} = 0,
\]
and hence the nontrivial subspace $\Span_k \{ e_n \mid l \leq n \} \subseteq V$ is $\pi(\Ocal)$-invariant, contradicting irreducibility of $\pi$. Similarly, $u^2$ cannot equal $\zeta^{-1} q^{-2l}$ for any $0 \geq l \in \Zbb$.

Hence, we may rescale $e_n$ for $1 \leq n \in \Nbb$ by multiplying it by the factor
\[
(1 - \zeta u^2 q^{2n} )^{-1} (1 - \zeta u^2 q^{2(n-1)})^{-1} \cdots (1 - \zeta u^2 q^2)^{-1}.
\]
After this rescaling, a direct calculation gives
\[
\pi(a) e_n = e_{n-1} , \;\; \pi(c) e_n = u q^n e_n , \;\; \pi(d) e_n = (1 - \zeta u^2 q^{2(n+1)} ) e_{n+1}, \quad n \in \Zbb.
\]
This shows that $\pi \cong \pi_{\zeta , u}$.

Now suppose that $\pi(a)^{n+1} e_0 = 0$ for some $n \in \Nbb$, and let $n_0$ be the smallest such integer.
Applying the operator $\pi( 1 - \zeta c^2 ) = \pi ( da )$ to $\pi(a)^{n_0} e_0$, we obtain
\[
(1 - \zeta u^2 q^{-2 n_0} ) \pi(a)^{n_0} e_0 = 0.
\]
Since $\pi(a)^{n_0} e_0 \neq0$, this forces
\begin{equation}\label{eq:constraint in uqZbb}
u^2 = \zeta^{-1} q^{2 n_0}, \quad \text{i.e.,} \quad u q^\Zbb \in \{\pm \eta^{-1} q^\Zbb\}.
\end{equation}

Now, if $\pi(d)^{n'_0} e_0 = 0$ for some $ n'_0 \in \Nbb$ as well, then the subspace
\[
\Span_k \{ \pi(a)^n e_0 , \, \pi(d)^n e_0 \mid n \in \Nbb \} \subseteq V
\]
is finite-dimensional, which is an invariant subspace by the relations $ad = 1 - q^2 \zeta c^2$ and $da = 1 - \zeta c^2$. Hence, irreducibility implies that $V$ is finite-dimensional. However, the same argument as in the proof of (a) using Proposition~\ref{prop:primitive ideals are maximal in each stratum} shows that
\[
\Ker (\pi)  = P^\zeta.
\]
In particular, this implies that the infinite-dimensional algebra $\Ocal/P^\zeta$ embeds into $\End(V)$, a contradiction.

Therefore, the vectors
\[
e_{-n} = \pi(a)^n e_0, \qquad 1 \leq n \leq n_0
\]
and
\[
e_n = (1 - q^{2(n+n_0)} )^{-1} \cdots (1 - q^{2(1 + n_0)})^{-1} \pi(d)^n e_0 , \qquad n \in \Nbb
\]
are nonzero, on which $\pi$ acts by
\[
\pi(a) e_n = e_{n-1}, \;\; \pi(c) e_n = u q^n e_{n} , \;\; \pi(d) e_n = ( 1 - q^{2 (n+1 + n_0)} ) e_{n+1}, \quad - n_0 \leq n \in \Zbb,
\]
with the understanding that $e_{-n_0 - 1} = 0$. This shows that $\pi\cong \pi^+ _{\zeta , u}$. Hence by (b),
\[
\pi \cong \pi^+ _{\zeta, \eta^{-1}} \quad \text{or} \quad \pi \cong \pi^+ _{\zeta, - \eta^{-1}}.
\]

The case $\pi(d)^n e_0 = 0$ for some $n \in \Nbb$ is proved similarly, yielding $\pi \cong \pi^- _{\zeta , \pm \eta^{-1}}$.
\end{proof}

\subsection{Torsion-free irreducible representations}\label{subsec:torsion-free irreps}

We describe the torsion-free simple modules of the primitive quotients from Proposition~\ref{prop:the primitive rings are q-GWAs}. We first explain the necessary noncommutative ring-theoretic terminology in detail so that the descriptions of torsion-free simple modules given below are self-contained. All rings and modules below are unital, and modules are left modules unless stated otherwise. All the basic material presented here can be found in \cite[Sections~0.7--0.8]{Cohn2006}.

\subsubsection*{Localizations of noncommutative rings}

A ring $R$ is called a \textit{domain} if $1\neq0$ and $ab = 0$ implies $a = 0$ or $ b = 0$ in $R$. Throughout this subsection, $R$ is a fixed domain. A \textit{unit} is an element with a two-sided multiplicative inverse.
Let $R$ be a domain and let $S\subseteq R\setminus\{0\}$ be a \textit{multiplicative subset}, which means that $1\in S$ and $s, t \in S$ implies $st\in S$.

The set $S$ satisfies the \textit{left Ore condition} if, for every $r\in R$ and $s\in S$, there exist $t\in S$ and $u\in R$ such that
\[
 tr=us.
\]
It satisfies the \textit{right Ore condition} if, for every such $r,s$, there exist $t\in S$ and $u\in R$ such that
\[
 rt=su.
\]
These conditions will ensure that denominators can be moved past numerators.

Let $S \subseteq R$ satisfy the left Ore condition. On the set $S \times R$, define an equivalence relation as
\begin{equation}\label{eq:equivalence relation for localization}
(s_1 , r_1) \sim (s_2, r_2) \Longleftrightarrow \exists t_1, t_2 \in R \text{ such that } t_1 s_1 = t_2 s_2 \in S \text{ and } t_1 r_1 = t_2 r_2.
\end{equation}
Let $S^{-1} R$ be the set of equivalence classes of this relation and denote the equivalence class corresponding to $(s, r) \in S \times R$ by
\[
[ (s,r) ]_{\sim} = s^{-1} r.
\]
On $S^{-1}R$, define an addition by
\[
s_1 ^{-1} r_1 + s_2 ^{-1} r_2 = (t_1 s_1)^{-1} ( t_1 r_1 + t_2 r_2 ) \text{ for any } t_1, t_2 \in R \text{ such that } t_1s_1 = t_2 s_2 \in S
\]
and a multiplication by
\[
( s_1 ^{-1} r_1 ) ( s_2 ^{-1} r_2 ) = (t_1 s_1)^{-1} t_2 r_2 \text{ for any } t_1 \in S, \, t_2 \in R \text{ such that } t_1 r_1 = t_2 s_2.
\]
Note that, in both cases, such $t_1$ and $t_2$ are provided by the left Ore condition. It is straightforward to show that $S^{-1}R$ becomes a ring with respect to these operations. We call it the \textit{left Ore localization of $R$ at $S$}.

Moreover, since we are assuming that $R$ is a domain, the map
\[
R \ni r \longmapsto 1^{-1} r \in S^{-1} R
\]
is an injective ring homomorphism. It has the following universal property: every ring homomorphism
$\varphi:R\to Q$ for which all $\varphi(s)$ are units extends uniquely to
\[
 \widetilde{\varphi}:S^{-1}R\longrightarrow Q,
 \qquad s^{-1}r\longmapsto\varphi(s)^{-1}\varphi(r).
\]

The \textit{right localization} $RS^{-1}$ is defined analogously, with fractions $rs^{-1}$ and the corresponding universal property. If both Ore conditions hold, the left and right localizations are canonically isomorphic by an isomorphism fixing $R$, as can be checked by applying the universal properties.

For a left $R$-module $M$, the \textit{left localization of $M$ at $S$}, denoted $S^{-1}M$, is defined as the set of equivalence classes of the equivalence relation on $S \times M$ given by
\[
(s_1 , m_1) \sim (s_2, m_2) \Longleftrightarrow \exists t_1, t_2 \in R \text{ such that } t_1 s_1 = t_2 s_2 \in S \text{ and } t_1 m_1 = t_2 m_2.
\]
An addition and a left $S^{-1}R$-multiplication can be defined on $S^{-1}M$ analogously to the operations on $S^{-1}R$, with respect to which $S^{-1}M$ becomes a left $S^{-1}R$-module.

By definition, the canonical $R$-linear map
\[
M \longrightarrow S^{-1}M , \qquad m \longmapsto 1^{-1}m
\]
has as its kernel
\[
M_{\textrm{tor}} = \{ m \in M \mid \exists s \in S \text{ such that } sm = 0 \}.
\]
Hence, this map is injective precisely when every element of $S$
acts injectively on $M$; this property is called \textit{$S$-torsion-freeness}. If $N$ is a left $S^{-1}R$-module, every
$R$-linear map $M \rightarrow N$ extends uniquely to an $S^{-1}R$-linear map $S^{-1}M \rightarrow N$, by sending $s^{-1}m$ to $s^{-1}$ times the image of $m$.

For a right $R$-module $N$, the \textit{right localization}, denoted $NS^{-1}$, is defined analogously and is a right $RS^{-1}$-module, and the kernel of the map $n \mapsto n 1^{-1}$ consists of those $n$ for which $ns=0$ for some $s\in S$.

\subsubsection*{Localizations of \texorpdfstring{$q$}{q}-GWAs}

Let
\[
 D=k[z],\qquad K=k(z),\qquad S=D\setminus\{0\}
\]
and fix $0 \neq f\in D$. Let $\sigma : D \rightarrow D$ denote the unique algebra automorphism determined by
\[
\sigma(z) = q z.
\]

Recall that the $q$-GWA $A_f$ is defined as the universal algebra over $k$ generated by $X , Y, z$ subject to the relations
\[
YX = f , \quad XY = \sigma(f) , \quad Xz = qz X, \quad Yz = q^{-1} z Y.
\]

The \textit{skew Laurent polynomial ring} $K[Y,Y^{-1};\sigma^{-1}]$ is the $K$-vector space with basis $\{ Y^i \mid i \in \Zbb \}$ equipped with the multiplication
\[
\Big( \sum_{i\in \Zbb} r_i Y^i \Big) \Big( \sum_{j \in \Zbb} s_j Y^j \Big) = \sum_{ i,j \in \Zbb } r_i \sigma^{-i} (s_j) Y^{i+j}.
\]

The $q$-GWA $A_f$ is embedded into $K[ Y, Y^{-1} ; \sigma^{-1} ]$ by the map
\[
X \mapsto \sigma(f) Y^{-1} , \qquad Y \mapsto Y, \qquad z \mapsto z.
\]
Indeed, one can easily check that the defining relations for $A_f$ hold for the images in $K[Y, Y^{-1}; \sigma^{-1}]$, and that the $k$-linearly spanning subset
\begin{equation}\label{eq:basis of q-GWA}
\{ z^k X^m \mid k \in \Nbb, \, m \in \Nbb \} \cup \{ z^k Y^n \mid k \in \Nbb , \, 1 \leq n \in \Nbb \} \subseteq A_f
\end{equation}
is mapped to a $k$-linearly independent subset of $K[ Y, Y^{-1} ; \sigma^{-1} ]$.

Since the skew Laurent polynomial ring is a domain, this shows $A_f$ is also a domain. Moreover, \eqref{eq:basis of q-GWA} is a $k$-linear basis and we get the following normal form
\begin{equation}\label{eq:q-GWA normal form}
 A_f = D \oplus \bigoplus_{n\geq1} DX^n \oplus \bigoplus_{n\geq1} DY^n.
\end{equation}

The multiplicative set $S=D\setminus\{0\}$ satisfies both the left and right Ore conditions in $A_f$. Indeed, let $u\in A_f$ and $s\in S$, and put
\[
v_i=
\begin{cases}
X^i, & i\geq0,\\
Y^{-i}, & i<0,
\end{cases}
\qquad i\in\Zbb.
\]
By \eqref{eq:q-GWA normal form}, we may write
\[
u=\sum_{i\in E}d_iv_i
\]
for some finite subset $E\subseteq\Zbb$ and $d_i\in D$. Set
\[
t_L=\prod_{i\in E}\sigma^i(s),
\qquad
t_R=\prod_{i\in E}\sigma^{-i}(s),
\]
both of which belong to $S$. Since $v_i s=\sigma^i(s) v_i$ for every $i\in\Zbb$, we have
\[
t_Lu
=
\left(
\sum_{i\in E}
\frac{t_Ld_i}{\sigma^i(s)}v_i
\right)s,
\qquad
ut_R
=
s\left(
\sum_{i\in E}
\frac{d_i\sigma^i(t_R)}{s}v_i
\right).
\]
By the choices of $t_L$ and $t_R$, all coefficients appearing in these expressions belong to $D$. Thus these serve as the left and right Ore identities for $(u,s)$, respectively.

It follows that
\begin{equation}\label{eq:localization of q-GWA}
 B_f:=S^{-1}A_f \cong K[Y,Y^{-1};\sigma^{-1}],
\end{equation}
where the isomorphism is given by the extension of the embedding $A_f \subseteq K[Y, Y^{-1} ; \sigma^{-1} ]$ to $B_f$ provided by the universal property of the localization. Note that in this special case, the equivalence relation \eqref{eq:equivalence relation for localization} can be written as
\[
(s_1, r_1) \sim (s_2, r_2) \Longleftrightarrow \exists t_1, t_2 \in S \text{ such that } t_1 s_1 = t_2s_2 \in S \text{ and } t_1 r_1 = t_2 r_2,
\]
that is, we can require $t_1 $ and $ t_2$ to lie in $S$ rather than the full $A_f$ because the condition $t_j s_j \in S$ forces $t_j \in S$ for any $t_j \in A_f$. An analogous remark also holds for the localization $S^{-1} M$ of any $A_f$-module $M$.

\begin{prop}\label{prop:localization as a vector space}
For every left $A_f$-module $M$, there is a well-defined $K$-linear isomorphism
\begin{equation*}
S^{-1}M \cong K\otimes_D M, \qquad s^{-1}m \longmapsto s^{-1} \otimes m.
\end{equation*}
\end{prop}
\begin{proof}
    The map is well-defined by the strengthened equivalence relation above. It has a $K$-linear inverse $K \otimes_D M \ni k \otimes m \mapsto k \cdot ( 1^{-1} m) \in S^{-1} M$.
\end{proof}

\subsubsection*{Division, one-sided ideals, and similarity}

A \textit{principal left ideal} of a ring $R$ is a left ideal of the form $Ru=\{ru:r\in R\}$; a \textit{principal right ideal} has the form $uR$. A \textit{principal left ideal domain} is a domain in which every left ideal is principal, and a \textit{principal right ideal domain} is defined by the analogous condition on right ideals.

The skew polynomial ring $K[Y;\sigma^{-1}]$, the $K$-linear span of the nonnegative powers of $Y$, is a subring of $K[Y,Y^{-1};\sigma^{-1}]$. For
\[
0 \neq r = \sum_{i \in \Nbb} d_i Y^i \in K[Y;\sigma^{-1}],
\]
let $\deg (r) \in \Nbb$ denote the largest $i \in \Nbb$ such that $d_i \neq 0$,
and call it the \textit{degree} of $r$. The ring $K[Y;\sigma^{-1}]$ admits a
\textit{left division algorithm}: for any $u,v \in K[Y;\sigma^{-1}]$ with
$v \neq 0$, there exist $Q,r \in K[Y;\sigma^{-1}]$ such that
\[
u = Qv + r,
\qquad
\text{where } r=0 \text{ or } \deg (r) < \deg (v).
\]
It follows that $K[Y;\sigma^{-1}]$ is a principal left ideal domain: every
nonzero left ideal is generated by an element of minimal degree. Similarly,
$K[Y;\sigma^{-1}]$ admits a \textit{right division algorithm}, and hence is
also a principal right ideal domain.

For a nonzero Laurent polynomial
\[
 u=\sum_{i=r}^s u_iY^i,\qquad u_r,u_s\neq0,
\]
define its \textit{width} by $\Wd(u)=s-r$.
The corresponding division algorithms in $B_f$ have remainders of
width strictly smaller than the width of the divisor, unless the
remainder is zero. In particular, $B_f$ is both a principal left ideal domain and a principal right ideal domain. Also, we have
\begin{equation}\label{eq:width addition formula}
 \Wd(uv)=\Wd(u)+\Wd(v),
 \qquad u,v \in B_f \setminus \{0 \},
\end{equation}
and
\begin{equation*}
 B_f^\times=\{rY^j \mid r\in K^\times,\ j\in\Zbb\}.
\end{equation*}
The first identity follows because the extreme coefficients of a
product are nonzero, which implies that the units are exactly the
elements of width zero.

A \textit{common right divisor} of $u,v\in R$ is an element $g$ such that $u=u_1g$ and $v=v_1g$ for some $u_1, v_1 \in R$. It is a \textit{greatest common right divisor} if every common right divisor $h$ also divides $g$ on the right, i.e.,
\[
u = u_1 ' h \text{ and } v = v_1 ' h \text{ for some } u_1 ', v_1 ' \in R \quad  \Longrightarrow \quad g = kh \text{ for some } k \in R.
\]
A \textit{common left multiple} of $u,v$ is an element $L$ such that $L=ru=sv$ for some $r, s \in R$. It is a \textit{least common left multiple} if
\[
L ' = r ' u = s' v \text{ for some } r', s' \in R \quad \Longrightarrow \quad L' = t L \text{ for some } t \in R.
\]
If $R$ is a principal left ideal domain, the notions of greatest common right divisor and least common left multiple are expressed by
\[
Ru+Rv=Rg,\qquad Ru\cap Rv=RL,
\]
respectively. For nonzero $u,v \in B_f$, the intersection $B_f u \cap B_f v$ (and hence their least common left multiple) is nonzero.

\textit{Common left divisors}, \textit{greatest common left divisors}, \textit{common right multiples}, and \textit{least common right multiples} are analogously defined, and the second and the last notions in a principal right ideal domain are expressed as
\[
uR+vR=gR,\qquad uR\cap vR=LR.
\]
Note that generators of left ideals in a principal left ideal domain are unique up to multiplication by a unit on the left; the right-ideal version uses multiplication by a unit on the right.

A nonzero nonunit $u \in R$ is called \textit{irreducible} if
\[
u = vw \text{ for } v,w \in R
\quad\Longrightarrow\quad
v \in R^\times \text{ or } w \in R^\times.
\]
Two elements $u,v \in R$ are called \textit{similar} if
\begin{equation}\label{eq:similarity via cyclic modules}
    R/Ru \cong R/Rv
\end{equation}
as left $R$-modules.
\begin{prop}\label{prop:similarity}
    Let $u,v \in R$. Then $u$ and $v$ are similar if and only if there exists $0 \neq w \in R$ such that
    \begin{equation}\label{eq:similarity in ideal level}
        Rv + Rw = R,
        \qquad
        Rv \cap Rw = Ruw.
    \end{equation}

    In particular, if $R$ is a principal left ideal domain, then $u$ and $v$ are similar if and only if there exists $0 \neq w \in R$ such that $1$ is a greatest common right divisor of $v$ and $w$, and $uw$ is a least common left multiple of $v$ and $w$.
\end{prop}
\begin{proof}
    Suppose that \eqref{eq:similarity in ideal level} holds. By the intersection identity, the map
    \[
        R/Ru \ni r + Ru \longmapsto rw + Rv \in R/Rv
    \]
    is well-defined. The same identity, together with cancellation of $w$, shows that the map is injective, while the sum identity implies that it is surjective.

    Conversely, suppose that an $R$-linear isomorphism
    $R/Ru \cong R/Rv$ is given. Consider the image of $1+Ru$ in $R/Rv$, and let $w \in R$ be a lift of this element. By $R$-linearity, the isomorphism is then given by
    \[
        R/Ru \ni r + Ru \longmapsto rw + Rv \in R/Rv.
    \]
    The surjectivity of the map implies the sum identity in
    \eqref{eq:similarity in ideal level}, while its well-definedness and injectivity imply the intersection identity.

    The final assertion follows from the corresponding characterizations of greatest common right divisors and least common left multiples in a principal left ideal domain.
\end{proof}

Note that, in $B_f$, since every left or right divisor of a unit is itself a unit by \eqref{eq:width addition formula}, the irreducibility of $u$ is equivalent to the maximality of the proper left ideal $B_f u$, or equivalently, of the proper right ideal $uB_f$. Consequently, the simple left $B_f$-modules are precisely
\begin{equation}\label{eq:simple Bf-modules}
 B_f/B_f u,\qquad u\in B_f\text{ irreducible}.
\end{equation}

\subsubsection*{Classification of torsion-free simple modules of \texorpdfstring{$q$}{q}-GWAs}

Henceforth, we assume that the defining polynomial $f\in D$ satisfies $f(0)\neq0$, which in particular implies $f\neq0$. This assumption holds in all cases of interest to us, namely $f=1$ and $f=1-\zeta z^2$ for $\zeta\in k^\times$; see Proposition~\ref{prop:the primitive rings are q-GWAs}.

The automorphism $\sigma$ acts on maximal ideals of $D$ by
\[
 \sigma((z-\lambda))=(z-q^{-1}\lambda), \qquad \lambda \in k.
\]
This defines a $\Zbb$-action on the set of maximal ideals. Since $q$ is not a root of unity, the orbit $\{(z)\}$ is a singleton, whereas every other orbit is infinite and has the form
\[
\{(z-q^n\lambda)\mid n\in\Zbb\},
\qquad \lambda\in k^\times.
\]
Following the terminology of \cite{BAVULA2004}, the former is called a \emph{cyclic orbit}, while the latter are called \emph{linear orbits}.

For nonzero $g,h\in D$, write $g\prec_q h$ if for any $\lambda , \mu \in k^\times$,
\begin{equation}\label{eq:q-order on polynomials}
g(\lambda)=h(\mu)=0 \quad \Longrightarrow \quad \lambda \neq q^{-i}\mu \text{ for all } i \in \Nbb.
\end{equation}
Note that this condition involves only nonzero roots. Although this is not stated explicitly in the definition preceding \cite[Theorem~6.3]{BAVULA2004}, a faithful translation of the definition preceding \cite[Theorem~5.3]{BAVULA2004} requires this restriction, since the maximal ideal $(z)$ does not lie in any linear orbit.

An element
\begin{equation}\label{eq:l-normal form}
 Z=\sum_{j=0}^mY^j\beta_{-j} \in D[Y; \sigma^{-1}],
 \qquad m\geq1,
 \quad\beta_0\beta_{-m}\neq0,
\end{equation}
is called \textit{$\ell$-normal} if
\begin{equation}\label{eq:l-normal condition}
 \beta_0\prec_q\beta_{-m} \quad \text{and} \quad \beta_0\prec_q f.
\end{equation}

\begin{thm}[Bavula--van Oystaeyen]\label{thm:classification of torsion-free simple modules over GWA}
Assume $f(0)\neq0$. The simple $D$-torsion-free $A_f$-modules are,
up to isomorphism, precisely
\begin{equation}\label{eq:torsionfree simple module from Z}
 M_Z=A_f/(A_f\cap B_fZ),
\end{equation}
where $Z$ has the form \eqref{eq:l-normal form} and satisfies:
\begin{enumerate}[label=\textup{(\roman*)}]
\item $Z$ is irreducible in $B_f$;
\item $Z$ is $\ell$-normal;
\item exactly one of $\beta_{-m}(0),\ldots,\beta_0(0)$ is nonzero.
\end{enumerate}
For two such elements $Z,Z'$,
\begin{equation}\label{eq:torsion free simple module equivalence}
 M_Z\cong M_{Z'}
 \quad\Longleftrightarrow\quad
 Z\text{ and }Z'\text{ are similar in }B_f.
\end{equation}
\end{thm}

\begin{proof}
See \cite[Theorem~6.3]{BAVULA2004}.
\end{proof}

\begin{rmk}\label{rmk:remark on f(0)}
The hypothesis $f(0)\neq0$ is used only to simplify the cyclic-orbit condition (CO) appearing in the general classification \cite[Theorem~5.13]{Bavula1997a}, as restated in \cite[Theorem~A and the preceding discussion]{Bavula1997b}. Indeed, $(z)$ is the unique maximal ideal of $D$ having a cyclic orbit under the automorphism $\sigma(z)=qz$. In general, the classification requires an additional condition at this orbit, namely
\[
A_f=A_f z + (A_f\cap B_f Z).
\]
When $f(0)\neq0$, \cite[Proposition~5.16]{Bavula1997a} identifies this condition with the requirement that exactly one of
\[
\beta_{-m}(0),\ldots,\beta_0(0)
\]
be nonzero, which is just the condition (iii) of Theorem~\ref{thm:classification of torsion-free simple modules over GWA}.

Although the condition $f(0) \neq 0$ is not explicitly included in the statement of \cite[Theorem~6.3]{BAVULA2004}, it cannot in general be discarded; see Proposition~\ref{prop:f(0) neq 0 is essential} below.
\end{rmk}

We call an element $Z$ satisfying conditions (i)--(iii) of Theorem~\ref{thm:classification of torsion-free simple modules over GWA} \textit{admissible}.

For example, let $f=1-z^2\in k[z]$ and consider
\begin{equation}\label{eq:admissible element-1}
Z=Yz+z-q\in D[Y;\sigma^{-1}].
\end{equation}
This element is admissible. Indeed, $Z$ is irreducible in $B_f=K[Y,Y^{-1};\sigma^{-1}]$ since $\Wd(Z)=1$. Moreover, $Z$ is $\ell$-normal: the only nonzero root of $\beta_0=z-q$ is $q$, which is distinct from $\pm q^{-i}$ for every $i\in\Nbb$ since $q$ is not a root of unity, while all roots of $f$ lie in $\{1 , -1 \}$ and $\beta_{-1}=z$ has no nonzero roots. Finally,
\[
\beta_{-1}(0)=0,
\qquad
\beta_0(0)=-q\neq0,
\]
so condition~(iii) is also satisfied.

Similarly, for the same polynomial $f=1-z^2$, the element
\begin{equation}\label{eq:admissible element-2}
Z=Yz-1\in D[Y;\sigma^{-1}]
\end{equation}
is admissible.
These two admissible elements will play a role in Section~\ref{sec:Algebraically and topologically irreducible representations}.

For the classification of the irreps of $\Ocal$, we need the following result. Recall that we are assuming that $q$ is not a root of unity and $f \neq 0$.

\begin{prop}\label{prop:torsion-free modules are faithful}
Every nonzero \( D \)-torsion-free \(A_f\)-module defines a faithful representation of \(A_f\).
\end{prop}

\begin{proof}
It suffices to prove that every nonzero two-sided ideal of \(A_f\)
has nonzero intersection with \(D\). Indeed, if \(M\) is a nonzero \(D\)-torsion-free \(A_f\)-module such that the kernel $I \subseteq A_f$ of the associated representation is nonzero, then
\[
I \cap D \neq 0,
\]
which contradicts the $D$-torsion-freeness of $M$.

To prove the claim, put
\[
v_i=
\begin{cases}
X^i, & i\geq0,\\
Y^{-i}, & i<0,
\end{cases} \qquad i \in \Zbb.
\]
Then, for any $g \in D$ and $i \in \Zbb$,
\[
v_i g = \sigma^i (g) v_i.
\]

Let \(I\) be a nonzero two-sided ideal of \(A_f\), and choose \( 0\neq u\in I \) of minimal width. By the normal form \eqref{eq:q-GWA normal form}, $u$ has a unique expression
\[
u = \sum_{i=r}^{s} d_i v_i,
\quad \text{for some }
d_i\in D \text{ with }
d_r\neq0
\text{ and }
d_s\neq0.
\]
Then
\[
u z - q^r z u = \sum_{i=r}^{s} ( q^i - q^r ) z d_i v_i = \sum_{i=r+1}^{s} ( q^i - q^r ) z d_i v_i \in I.
\]
If \( r \neq s \), then this element is nonzero, since
\[
(q^s-q^r) z d_s \neq 0
\]
by the assumption that \(q\) is not a root of unity. On the other hand, its width is at most $s-r-1$, which is strictly smaller than \( \Wd(u) =  s-r\), contradicting the minimality of \( u \). Therefore \(r=s\). Hence,
\[
u = d v_n \quad \text{for some } 0 \neq d \in D \text{ and } n \in \Zbb.
\]

If \(n=0\), then \( u = d \in I\cap D\), and hence \(I\cap D\neq0\).

Suppose that \(n>0\). Then \( u = dX^n \), and hence
\begin{align*}
Y^n u =
Y^n dX^n =
\sigma^{-n}(d)Y^nX^n =
\sigma^{-n}(d)
\prod_{j=0}^{n-1}\sigma^{-j}(f) \in I \cap D,
\end{align*}
which is nonzero since \( f \neq 0 \). Thus, $I \cap D \neq 0$.

Finally, suppose that \(n<0\), and put \( m = -n > 0 \). Then \( u = d Y^m \), so
\begin{align*}
X^m u = X^m d Y^m = \sigma^m ( d ) X^m Y^m = \sigma^m ( d ) \prod_{j=1}^{m} \sigma^j (f) \in I \cap D,
\end{align*}
which is nonzero since $ f \neq 0 $. Hence, $I \cap D \neq 0$.
\end{proof}

\subsection{Classification of irreducible representations}

Let $\zeta\in k^\times$. Recall that the algebras
\[
A^\pm=\Ocal/P^\pm \qquad\text{and}\qquad A^\zeta=\Ocal/P^\zeta
\]
are $q$-GWAs associated with the defining polynomials
\[
f^\pm =1 \qquad\text{and}\qquad f^\zeta =1-\zeta z^2
\]
in $k[z]$, respectively. Let
\[
B^\pm=S^{-1}A^\pm \qquad\text{and}\qquad B^\zeta=S^{-1}A^\zeta
\]
be their Ore localizations. We denote by $\Adm^\pm$ and $\Adm^\zeta$ the sets of admissible elements in $A^\pm$ and $A^\zeta$, respectively, in the sense of Theorem~\ref{thm:classification of torsion-free simple modules over GWA}. For $Z\in\Adm^\pm$ and $W\in\Adm^\zeta$, let
\[
M_Z^\pm \qquad\text{and}\qquad M_W^\zeta
\]
denote the corresponding torsion-free simple modules. Finally, we denote the similarity relations in $B^\pm$ and $B^\zeta$ by $\sim^\pm $ and $ \sim^\zeta$, respectively.

By Proposition~\ref{prop:torsion-free modules are faithful}, every simple \(D^\pm\)-torsion-free \(A^\pm\)-module and every simple \(D^\zeta\)-torsion-free \(A^\zeta\)-module defines a faithful irrep. Hence their pullbacks to \(\Ocal\) have kernels \(P^\pm\) and \(P^\zeta\),
respectively.

Applying Theorem~\ref{thm:classification of torsion-free simple modules over GWA} to the cases $f^\pm = 1$ and $f^\zeta = 1 - \zeta z^2$, and combining the resulting classification of torsion-free simple modules with Theorems~\ref{thm:irreps of O(SLq(2,C)) corresponding to inhomogeneous Joseph strata}--\ref{thm:irreps of O(SLq(2,C)) corresponding to homogeneous Joseph strata}, we obtain the following classification of irreps of $\Ocal$.

\begin{thm}\label{thm:classification of irreps of O(SLq(2,C))}
For $P \in \Prim( \Ocal )$, denote by $\Irr_P (\Ocal)$ the set of equivalence classes of irreps with kernel $P$. Then we have 
\begin{itemize}[leftmargin=10pt, itemindent=1em]
\item $ \Irr_{\mathfrak{m}^\zeta} (\Ocal) = \big\{\epsilon^\zeta \big\} $ for $ \zeta \in k^\times $;
\item $ \Irr_{P^\pm}(\Ocal) = \big\{\pi_u^\pm \mid uq^\Zbb \in k^\times/q^{\Zbb} \big\} \coprod \big\{ M^\pm _Z \mid [ Z ]_{\sim^\pm} \in \Adm^\pm / \sim^\pm \big\} $;
\item $\begin{aligned}[t] \Irr_{P^{\zeta}}(\Ocal) = &\big\{ \pi _{\zeta ,u} \mid uq^\Zbb \in (k^\times/q^\Zbb) \setminus \{\pm \eta^{-1} q^\Zbb \} \big\} \coprod \big\{ \pi^+ _{\zeta , \eta^{-1}} , \, \pi^+ _{\zeta, -\eta^{-1}} \big\} \\
&\coprod \big\{ \pi^- _{\zeta, \eta^{-1}} , \, \pi^- _{\zeta , -\eta^{-1}} \big\} \coprod \big\{ M^{\zeta} _Z \mid [Z]_{\sim^{\zeta}} \in \Adm^{\zeta} / \sim^{\zeta} \big\} \text{ for } \zeta = \eta^2 \in k^\times . 
\end{aligned}$
\end{itemize}
In each case, the representations appearing on the right-hand sides are mutually inequivalent for distinct values of the indicated parameters. If $k$ has characteristic $2$, each of the two middle subsets in the description of $\Irr_{P^\zeta}(\Ocal)$ reduces to a singleton.
\end{thm}

\subsection{Appendix: Rational-function realization of torsion-free simple modules}\label{sec:Appendix: Rational-function realization of torsion-free simple modules}

Theorem~\ref{thm:classification of irreps of O(SLq(2,C))} completes the objective of Section~\ref{sec:irreps}. However, the descriptions of the torsion-free modules and their similarity conditions remain somewhat abstract. We therefore provide a more concrete realization of these modules, and a concrete criterion for their equivalence. More specifically, we realize them as cyclic submodules of $K^m$ for some $1 \leq m \in \Nbb$ on which $z$ acts by multiplication by $z$. Note that this condition forces any nonzero polynomial $p \in D$ to act injectively on $K^m$.
Some parts of this subsection were developed with the assistance of ChatGPT.

Throughout this subsection, fix a polynomial $f \in D$ with $f(0) \neq 0$. Let $Z \in A_f$ be an admissible element as in Theorem~\ref{thm:classification of torsion-free simple modules over GWA}. The natural map
\[
M_Z = A_f/(A_f \cap B_f Z) \longrightarrow B_f/B_f Z
\]
is injective and identifies $M_Z$ with the cyclic $A_f$-submodule of $B_f/B_f Z$ generated by $1+B_fZ$. Moreover, this map extends after localization to a $B_f$-linear isomorphism
\begin{equation}\label{eq:localization of MZ}
    S^{-1}M_Z \cong B_f/B_f Z.
\end{equation}

The following provides an algebraic invariant of the torsion-free simple modules.

\begin{defn}\label{defn:localization rank}
For an $A_f$-module $M$, its \textbf{localization rank} is defined as
\[
 \rk_D(M) =\dim_K(S^{-1}M)=\dim_K(K\otimes_D M).
\]
\end{defn}

\begin{prop}\label{prop:localization rank}
Every nonzero $D$-torsion-free simple $A_f$-module has finite positive localization rank. In fact, for an admissible $Z$ as in \eqref{eq:l-normal form},
\[
 \rk_D(M_Z)=m = \deg(Z).
\]
\end{prop}
\begin{proof}
By \eqref{eq:localization of MZ}, we need to compute the $K$-dimension of $B_f/B_fZ$. Moving the coefficients of $Z$ to the left gives
\[
Z=\sum_{j=0}^m p_jY^j, \qquad p_j = \sigma^{-j} (\beta_{-j}) \in D.
\]
Let $\ell_j = p_j / p_m$ for $ 0 \leq j \leq m $. Then,
\[
L = p_m^{-1}Z =Y^m+\ell_{m-1}Y^{m-1}+\cdots+\ell_0,
\]
and the left ideals $B_f Z$ and $B_f L$ coincide.
Let $\overline{1}=1+B_fL$. We show that
\[
\Bcal_Z := \big\{ \overline{1},\ Y\overline{1},\ldots,Y^{m-1}\overline{1} \big\} \subseteq B_f / B_f L
\]
is a $K$-basis. For $k\geq0$, the equality $Y^kL\overline{1}=0$ expresses $Y^{k+m}\overline{1}$ in terms of lower nonnegative powers:
\begin{equation}\label{eq:action of Y wrt BZ}
 Y^{k+m}\overline{1}
 =-\sum_{j=0}^{m-1}\sigma^{-k}(\ell_j)Y^{k+j}\overline{1}.
\end{equation}
Hence, by induction, we have $Y^{k+m} \overline{1} \in \Span_K \Bcal_Z $.

For $r\geq1$, the equality $Y^{-r}L\overline{1}=0$ has nonzero
coefficient $\sigma^r(\ell_0)$ at $Y^{-r}\overline{1}$. Every other exponent in that equality is strictly greater than $-r$. Starting with $r=1$ and proceeding by induction therefore proves $Y^{-r} \overline{1} \in \Span_K \Bcal_Z$.

Since $B_f = \Span_K \{ Y^r \mid r \in \Zbb \}$, the preceding two steps show that $\Bcal_Z$ spans $B_f / B_f L$ over $K$.

To prove linear independence, note that a nonzero linear combination of $\Bcal_Z$ would give a nonzero polynomial $P$ of degree at most $m-1$ in $B_f L$. Write $P = Q L$ with $ Q\neq0 $. The width additivity \eqref{eq:width addition formula} gives
\[
m-1 \geq  \Wd(P)=\Wd(Q)+m\geq m,
\]
a contradiction. This proves that $\Bcal_Z$ is a $K$-linear basis and hence
\[
\rk_D (M_Z) = \dim_K ( S^{-1} M_Z ) = \dim_K ( B_f / B_f Z ) = \dim_K (B_f / B_f L ) = m.
\]
\end{proof}

The proof of Proposition~\ref{prop:localization rank} provides a concrete $K$-basis for $S^{-1}M_Z \cong B_f/B_fZ$:
\begin{equation}\label{eq:basis of Bf/BfZ}
\Bcal_Z = \{ Y^j + B_f Z \mid 0 \leq j \leq m-1 \}
\end{equation}
We now give a concrete realization of the torsion-free simple modules.

\begin{thm}\label{thm:concrete realization of torsion free modules}
Let $Z\in D[Y;\sigma^{-1}]$ be admissible as in \eqref{eq:l-normal form}, and define
\begin{equation*}
p_j=\sigma^{-j}(\beta_{-j})\in D \quad (0 \leq j \leq m), \qquad \ell_j=\frac{p_j}{p_m}\in K \quad (0\leq j<m).
\end{equation*}
Let $e_0,\ldots,e_{m-1}$ denote the standard basis of $K^m$, and define $C_Z\in GL(m,K)$ by
\begin{equation}\label{eq:companion matrix}
C_Z e_j = e_{j+1} \quad (0\leq j<m-1), \qquad C_Ze_{m-1}= -\sum_{j=0}^{m-1}\ell_j e_j.
\end{equation}

For column vectors $v(z)\in K^m$, define
\begin{align}\label{eq:concrete realization of torsion free modules}
(Xv) (z) & = f(qz) C_Z(qz)^{-1} v(qz), \\
(Yv) (z) & = C_Z(z) v(q^{-1}z), \nonumber\\
(zv) (z) & = z v(z). \nonumber
\end{align}
These formulas define an $A_f$-module structure on $K^m$. This action extends to a simple $B_f$-module structure for which the map
\[
\Theta_Z:B_f/B_fZ\longrightarrow K^m, \qquad \Theta_Z(Y^j+B_fZ)=e_j \quad (0 \leq j < m),
\]
is a $B_f$-module isomorphism.

Under this identification, the canonical embedding of $M_Z$ into $K^m$ is given by the injective $A_f$-linear map
\begin{equation}\label{eq:torsion free simple module embedding}
\iota_Z : M_Z \longrightarrow K^m, \qquad u + ( A_f \cap B_f Z ) \longmapsto u e_0 \quad (u \in A_f).
\end{equation}
Its image $\Mcal_Z:=\iota_Z(M_Z) = A_f e_0$ satisfies
\begin{equation}\label{eq:image of MZ}
D^m\subseteq \Mcal_Z\subseteq K^m.
\end{equation}
\end{thm}

\begin{proof}
First observe that $\det(C_Z)=(-1)^m\ell_0\neq 0$. Hence, $C_Z$ is invertible over $K$. Define a $k$-linear operator $T : K^m \rightarrow K^m$ by
\[
\bigl( T (v) \bigr) (z) = C_Z (z) v(q^{-1}z), \qquad v\in K^m.
\]
Its inverse is given by
\[
\bigl(T^{-1}(v)\bigr)(z) = C_Z(qz)^{-1}v(qz), \qquad v\in K^m.
\]
Moreover,
\[
T(rv)=\sigma^{-1}(r)T(v), \qquad r\in K,\, v\in K^m.
\]
Equivalently, $Tr=\sigma^{-1}(r)T$ as operators on $K^m$.

It follows that the three operators $\{ \sigma(f)T^{-1}, \,T,\, z \}$, which are precisely the operators appearing on the right-hand sides of \eqref{eq:concrete realization of torsion free modules}, satisfy the defining relations of $A_f$. Hence they define an $A_f$-module structure on $K^m$.

Since every element $r\in S=D\setminus\{0\}$ acts invertibly on $K^m$, this $A_f$-module structure extends, by the universal property of localization, to a $B_f$-module structure.

From \eqref{eq:action of Y wrt BZ}, we see that, with respect to the $K$-basis \eqref{eq:basis of Bf/BfZ}, the (non-$K$-linear) action of $Y$ on $B_f/B_f Z$ coincides with the (non-$K$-linear) action of $T$ on $K^m$ with respect to the $K$-basis $\{ e_0 , \ldots, e_{m-1}\}$, and both satisfy the same commutation rule with multiplication by scalars in $K$. Therefore, the $K$-linear isomorphism
\[
\Theta_Z  : B_f/B_f Z \longrightarrow K^m, \qquad Y^j + B_f Z \longmapsto e_j \quad (0 \leq j < m)
\]
intertwines the actions of $Y$. Since $B_f=K[Y,Y^{-1};\sigma^{-1}]$, it follows that $\Theta_Z$ is a $B_f$-module isomorphism.

Now, we see the $B_f$-module structure \eqref{eq:concrete realization of torsion free modules} on $K^m$ is simple by \eqref{eq:simple Bf-modules}.

Finally, the canonical map
\[
A_f \longrightarrow B_f/B_f Z, \qquad u \longmapsto u + B_f Z \quad (u \in A_f)
\]
has kernel $A_f \cap B_f Z$, and its image is the cyclic $A_f$-submodule generated by $1 + B_f Z$. Via $\Theta_Z$, this gives the injective map \eqref{eq:torsion free simple module embedding} and identifies its image with $\Mcal_Z = A_f e_0$. Since
\[
e_j = Y e_{j-1} \in A_f e_0, \qquad 1\leq j<m,
\]
we obtain $e_0,\ldots,e_{m-1}\in \Mcal_Z$. As $\Mcal_Z$ is a $D$-submodule of $K^m$, this yields
\[
D^m\subseteq \Mcal_Z.
\]
This proves \eqref{eq:image of MZ}.
\end{proof}

The following provides a concrete realization of the similarity condition of Theorem~\ref{thm:classification of torsion-free simple modules over GWA}.

\begin{thm}\label{thm:concrete realization of similarity}
Let $Z,Z' \in D[Y; \sigma^{-1}]$ be two admissible elements of degrees $m , m'$, respectively. Let $C_Z \in GL( m ,K ) $ and $C_{Z'} \in GL( m', K )$ denote the companion matrices defined as in \eqref{eq:companion matrix}. Then, $M_Z\cong M_{Z'}$ if and only if $m = m'$ and, for some $0 \neq P \in \operatorname{Mat}_m(K)$,
\begin{equation}\label{eq:concrete realization of similarity}
P(z)C_Z(z)=C_{Z'}(z)P(q^{-1}z).
\end{equation}
In this case, $P$ is automatically invertible, and the $K$-linear map
\[
P: K^m \longrightarrow K^m , \qquad v \longmapsto Pv
\]
restricts to an $A_f$-linear isomorphism $\mathcal M_Z \rightarrow \mathcal M_{Z'}$.
\end{thm}
\begin{proof}
By \eqref{eq:torsion free simple module equivalence} and \eqref{eq:similarity via cyclic modules}, $M_Z \cong M_{Z'}$ if and only if $B_f / B_f Z \cong B_f / B_f Z'$. By Theorem~\ref{thm:concrete realization of torsion free modules}, this is equivalent to $m = m'$ and the existence of $P \in GL(m, K)$ such that the $K$-linear isomorphism
\[
P : K^m \longrightarrow K^m
\]
is a $B_f$-linear isomorphism, where the domain is equipped with the $B_f$-module structure induced by $Z$ as in Theorem~\ref{thm:concrete realization of torsion free modules}, and the codomain with the one induced by $Z'$. By \eqref{eq:concrete realization of torsion free modules}, the condition that $P$ intertwines the two $Y$-actions is equivalent to \eqref{eq:concrete realization of similarity}.

Conversely, any nonzero $P \in \operatorname{Mat}_m(K)$ satisfying \eqref{eq:concrete realization of similarity} defines a nonzero $B_f$-linear map between the corresponding simple $B_f$-modules. By Schur's lemma, this implies $P \in GL(m,K)$.

If this condition holds, then it follows from Proposition~\ref{prop:unique simple submodule} proved below that $P$ maps $\Mcal_Z$ onto $\Mcal_{Z'}$.
\end{proof}

Torsion-free simple modules of localization rank~$1$ admit a particularly simple description. We therefore record their explicit realization in the following corollary.

\begin{cor}\label{cor:torsion free simple modules of localization rank 1}
A torsion-free simple $A_f$-module admits a realization on a subspace of $K$, with $z$ acting by multiplication by $z$, if and only if its localization rank is $1$. For an admissible $Z = Y\beta_{-1} + \beta_0 \in D[Y; \sigma^{-1}]$, set
\[
    h = -\frac{\beta_0}{\sigma^{-1}(\beta_{-1})} \in K.
\]
Then the corresponding rational-function realization is given by
\begin{equation}\label{eq:torsion free simple modules of localization rank 1}
    (Xr)(z) = \frac{f(qz)}{h(qz)}r(qz), \qquad
    (Yr)(z) = h(z)r(q^{-1}z), \qquad
    (zr)(z) = z\,r(z).
\end{equation}
The underlying subspace $\Mcal_Z = A_f \cdot 1 \subseteq K$ satisfies
\[
    D \subseteq \Mcal_Z \subseteq K.
\]

Moreover, for two admissible elements $Z = Y \beta_{-1} + \beta_0 $ and $Z' = Y \beta_{-1} ' + \beta_0 '$,
\[
M_Z \cong M_{Z'} \quad \Longleftrightarrow \quad \exists P \in K^\times \text{ such that } P(z) \frac{ \beta_0 (z) }{ \beta_{-1} (q^{-1} z) } = P( q^{-1} z ) \frac{ \beta_0 ' (z)}{ \beta' _{-1} (q^{-1} z) }.
\]
\end{cor}
\begin{proof}
The formulas, inclusion, and equivalence criterion follow by specializing Theorems~\ref{thm:concrete realization of torsion free modules} and \ref{thm:concrete realization of similarity} to $m=1$, in which case we have $C_Z = h$. It remains to show that if a torsion-free simple module $M$ admits a $D$-linear embedding into $K$, then $\rk_D(M)=1$.

Indeed, any injective $D$-linear map $M \rightarrow K$ induces an injective $K$-linear map $S^{-1}M \rightarrow K$ upon localization. Since $S^{-1}M$ is nonzero, its image is a nonzero $K$-subspace of $K$, and hence has dimension $1$ over $K$. Therefore,
\[
    \rk_D(M)
    = \dim_K(S^{-1}M)
    = 1.
\]
\end{proof}

In view of the following proposition, the descriptions of the simple $B_f$-modules $K^m$ given in Theorem~\ref{thm:concrete realization of torsion free modules} completely determine the corresponding simple $A_f$-submodule. Thus, the lack of an explicit description of the image of the $A_f$-linear embedding $\iota_Z : M_Z \rightarrow K^m$ is not a big obstruction.

\begin{prop}\label{prop:unique simple submodule}
A simple $B_f$-module contains at most one simple $A_f$-submodule.
\end{prop}
\begin{proof}
Let $M_1,M_2$ be simple $A_f$-submodules of a simple $B_f$-module $N$. For each $i = 1, 2$, the $K$-linear span $K M_i$ is a $B_f = K[Y , Y^{-1} ; \sigma^{-1}]$-submodule. Indeed,
\[
Y K M_i = \sigma^{-1} (K) Y M_i \subseteq KM_i 
\]
and
\[
Y^{-1} K M_i = Y^{-1} f K M_i = X KM_i = \sigma(K) X M_i \subseteq K M_i.
\]
Since $ K M_i\neq0 $, simplicity gives $ K M_i = N$.

Choose $0\neq u \in M_1$. Then, since $ M_1 \subseteq N = K M_2$, we have
\[
u=\sum_{j=1}^k r_jv_j \quad \text{for some} \quad r_j \in K, \, v_j \in M_2.
\]
Choose $s \in S$ such that $s r_j \in D$ for all $1 \leq j \leq k$. Then,
\[
 s u = \sum_{j=1}^k ( s r_j ) v_j \in M_1 \cap M_2.
\]
It is nonzero because $s$ is a unit in $B_f$. As the intersection is an $A_f$-submodule of $M_1$ and $M_2$, simplicity gives
\[
M_1 = M_1 \cap M_2 = M_2.
\]
\end{proof}

We close this section with the following proposition, which shows that the condition $f(0) \neq 0$ in Theorem~\ref{thm:classification of torsion-free simple modules over GWA} is indispensable.

\begin{prop}\label{prop:f(0) neq 0 is essential}
Let $f(z) = z \in D$ and $Z = Y \beta_{-1} + \beta_0 \in D[Y; \sigma^{-1}] $ with
\[
\beta_{-1} = 1, \qquad \beta_0 = - z.
\]
Then $Z$ satisfies Conditions~(i)--(iii) in Theorem~\ref{thm:classification of torsion-free simple modules over GWA}, but the $A_f$-module
\[
M_Z = A_f/(A_f\cap B_fZ)
\]
is not simple.
\end{prop}
\begin{proof}
Since $Z= Y - z$ has width one, it is irreducible in $B_f$. Moreover, since $\beta_0$ has $0$ as its unique root, the $\ell$-normality condition holds automatically because the definition tests only nonzero roots. Finally, since $\beta_{-1} (0 ) = 1 \neq 0$ and $\beta_0(0) = 0$, exactly one of its coefficients is nonzero at $0$. Thus, $Z$ satisfies Conditions~(i)--(iii) of Theorem~\ref{thm:classification of torsion-free simple modules over GWA}.

By the proof of Theorem~\ref{thm:concrete realization of torsion free modules}, which does not depend on the simplicity of $ M_Z $, there is a $B_f$-module isomorphism
\[
B_f / B_f Z \cong K,
\]
where $K$ is equipped with the action
\[
(Xr)(z)=r(qz), \quad (Yr) (z) = z \, r( q^{-1} z) , \quad (zr)(z)=z \,r(z), \qquad r\in K.
\]
Hence, in this case, we have
\[
A_f / ( A_f \cap B_f Z ) \cong A_f \cdot 1 = D \subseteq K.
\]
It is now immediate that the nonzero proper subspace
\[
zD \subsetneqq D
\]
is invariant under $z$, $X$, and $Y$, and therefore forms a proper $A_f$-submodule.
\end{proof}

\section{Topologically irreducible representations}\label{sec:top-irreps}

In this section, we study top-irreps of \(\Ocal\) on complex Banach spaces. Accordingly, we specialize to $k=\Cbb$ and $q\in\Cbb^\times$ with $|q|<1$ throughout the rest of the paper. The case \(|q|>1\) follows by inversion, since
\[
\Ocal
\cong
\Ocal(SL_{q^{-1}}(2,\Cbb))
\]
via the algebra isomorphism determined by
\[
a\longmapsto d,\qquad
b\longmapsto c,\qquad
c\longmapsto b,\qquad
d\longmapsto a.
\]
Thus, every result established for $|q|<1$ yields the corresponding result for $|q|>1$ upon precomposing with this isomorphism and replacing $q$ by $q^{-1}$. The case \(|q|=1\) will not be considered, thereby excluding the root-of-unity cases.

\subsection{Invariant subspace problem}\label{sec:Invariant subspace problem}

In the classification of top-irreps of $\Ocal$, a form of the invariant subspace problem will play a role. We therefore make a brief digression to describe the relevant version of this problem.

\subsubsection*{Classical invariant subspace problem}

Let $X$ be a Banach space. For $T\in\Bcal(X)$, let
\[
\Inv(T)
=
\left\{
M\subseteq X
\;\middle|\;
M\text{ is a closed subspace and }T(M)\subseteq M
\right\}.
\]
The operator $T$ determines a representation
\[
\pi_T:\Cbb[z]\longrightarrow\Bcal(X),
\qquad
p\longmapsto p(T).
\]
Conversely, every representation of $\Cbb[z]$ on $X$ by bounded operators is uniquely determined by the image of $z$. Thus, bounded operators on $X$ are in one-to-one correspondence with bounded representations of $\Cbb[z]$ on $X$. Under this correspondence, $\pi_T$ is topologically irreducible if and only if
\[
\Inv(T)=\{ 0 , X \}.
\]

Recall that $\TopIrr(\Cbb[z])$ denotes the set of bounded equivalence classes of top-irreps of $\Cbb[z]$. Since $\Cbb[z]$ has a countable linear basis, the representation space of every top-irrep is necessarily separable. Moreover, every bounded operator on a finite-dimensional complex Banach space of dimension greater than $1$ has a nontrivial invariant subspace. It follows that
\[
\TopIrr(\Cbb[z])
\cong
\Irr(\Cbb[z])
\coprod
C_{\ISP},
\]
where $\Irr(\Cbb[z])$ is given by the set of characters
\[
\Irr(\Cbb[z])
=
\left\{
\epsilon^\zeta:\Cbb[z]\longrightarrow\Cbb
\;\middle|\;
\zeta\in\Cbb
\right\} \cong \Cbb,
\qquad
\epsilon^\zeta(p)=p(\zeta),
\]
and
\[
C_{\ISP}
=
\left\{
(X,T)
\;\middle|\;
\begin{array}{l}
X\text{ is a separable infinite-dimensional Banach space},\\
T\in\Bcal(X),\quad
\Inv(T)=\{ 0 , X \}
\end{array}
\right\}
\big/
\sim_b,
\]
where $ (X,T) \sim_b (Y,S) $ if and only if there exists a bounded linear isomorphism $U:X \rightarrow Y$ such that $U T = S U$. This is precisely the notion of bounded equivalence on the representation side. By the Banach--Mazur theorem, one may choose representatives $X$ among the closed subspaces of $C([0,1])$. Hence, $C_{\ISP}$ is a set.

Thus, $C_{\ISP}$ consists precisely of the bounded similarity classes of counterexamples to the \textit{invariant subspace problem} (ISP) in the Banach-space setting. It is known, by the work of Enflo and Read \cite{Enflo1987,Read1985}, that $C_\ISP$ is nonempty. On the other hand, if we let
\[
C_{\ISP}^{\Hilb}
=
\big\{
[(\Hcal,T)]_{\sim_b}\in C_{\ISP}
\mid
\Hcal\text{ is a Hilbert space}
\big\},
\]
then the classical ISP for separable infinite-dimensional Hilbert spaces asks precisely whether
\[
C_{\ISP}^{\Hilb} = \varnothing.
\]
For background on this problem, see \cite{chalendar,chalendar2025}. A recent preprint by Claude (Anthropic) \cite{ClaudeInvariantSubspace2026} announces a bounded operator on $\ell^2(\Nbb,\Cbb)$ whose only closed invariant subspaces are $\{0\}$ and the whole space. If correct, this construction would imply $C_{\ISP}^{\Hilb}\neq\varnothing$. The results of the present paper do not rely on the validity of this announcement.

\subsubsection*{Bi-invariant subspace problem}

For the classification of top-irreps of $\Ocal$, the relevant object is $\TopIrr(\Cbb[z,z^{-1}])$. Let $X$ be a Banach space. The representation
\[
\pi_T:\Cbb[z]\longrightarrow\Bcal(X)
\]
associated with $T\in\Bcal(X)$ extends to a representation of $\Cbb[z,z^{-1}]$ if and only if $T$ is invertible, in which case the extension is uniquely determined by $\pi_T(z^{-1})=T^{-1}$.
Thus, invertible bounded operators on $X$ are in one-to-one correspondence with bounded representations of $\Cbb[z,z^{-1}]$ on $X$.

For \(T \in \Bcal(X)^\times\), put
\[
\Inv_{\mathrm{bi}}(T)
=
\Inv(T)\cap\Inv(T^{-1}).
\]
Since \(T\) is invertible, this can equivalently be written as
\[
\Inv_{\mathrm{bi}}(T)
=
\left\{
M\subseteq X
\;\middle|\;
M\text{ is a closed subspace and }T(M)=M
\right\}.
\]
We call such subspaces \textit{bi-invariant}. Under the correspondence above, $\pi_T$ is topologically irreducible if and only if
\[
\Inv_{\mathrm{bi}}(T)=\{ 0 , X \}.
\]

This leads naturally to the following question, which we call the \textit{bi-invariant subspace problem} (BISP):

\begin{quote}
Does every invertible bounded operator \( T \) on a separable
infinite-dimensional Banach space admit a nonzero proper closed
subspace \( M \) such that $T( M ) = M$?
\end{quote}

The BISP is stronger than the classical ISP in the following sense. Suppose that the BISP had an affirmative answer, and let $T\in\Bcal(X)$ be arbitrary. Choose $\lambda\in\Cbb$ with $|\lambda|>\|T\|$. Then $\lambda-T$ is invertible, so there exists a nonzero proper closed subspace $M\subseteq X$ such that
\[
(\lambda-T)(M)=M.
\]
In particular, $(\lambda-T)(M)\subseteq M$, and hence $T(M)\subseteq M$. Thus, an affirmative answer to the BISP would imply an affirmative answer to the ISP. This implies that the set
\[
C_{\BISP}
=
\left\{
(X,T)
\;\middle|\;
\begin{array}{l}
X\text{ is a separable infinite-dimensional Banach space},\\
T\in\Bcal(X)^\times,\quad
\Inv_{\mathrm{bi}}(T)=\{ 0 ,X\}
\end{array}
\right\}
\big/
\sim_b
\]
is also nonempty.

The corresponding Hilbert space problem asks whether
\[
C_{\BISP}^{\Hilb}
=
\big\{
[(\Hcal,T)]_{\sim_b}\in C_{\BISP}
\mid
\Hcal\text{ is a Hilbert space}
\big\}
\]
is empty. The scalar-translation argument above shows that a counterexample to the Hilbert space ISP would also yield a counterexample to the Hilbert space BISP. Thus the announced construction in \cite{ClaudeInvariantSubspace2026}, if correct, would imply $C_{\BISP}^{\Hilb}\neq\varnothing$.

Finally, as above, we have
\begin{equation}\label{eq:TopIrr(C[z,z inv])}
\TopIrr(\Cbb[z,z^{-1}])
\cong
\Irr(\Cbb[z,z^{-1}])
\coprod
C_{\BISP},
\end{equation}
where $\Irr( \Cbb[z, z^{-1}] )$ is given by
\[
\Irr(\Cbb[z,z^{-1}])
=
\{ \epsilon^\zeta \mid \zeta \in \Cbb^\times \}
\cong \Cbb^\times.
\]
Thus, the non-character elements of $\TopIrr(\Cbb[z,z^{-1}])$ are precisely the bounded similarity classes of counterexamples to the bi-invariant subspace problem.

Note that if $[(X,T)]_{\sim_b} \in C_\BISP$, then
\[
\{T^n \mid n \in \Zbb \}
\]
is linearly independent. Otherwise, a nontrivial polynomial relation for $T$ would imply that, for any $0\neq\xi\in X$,
\[
\overline{\Span_\Cbb\{T^n\xi\mid n\in\Zbb\}}
\]
is a nonzero finite-dimensional closed invariant subspace. By topological irreducibility, this subspace must equal $X$, contradicting the infinite-dimensionality of $X$. Consequently,
\begin{equation}\label{eq:faithfulness of CBISP-irreps}
\pi_T:\Cbb[z,z^{-1}]\longrightarrow\Bcal(X) \text{ is faithful for every } [(X,T)]_{\sim_b}\in C_\BISP.
\end{equation}

\subsection{Structural results for bounded representations}
\label{sec:structural bounded representations}

\begin{thm}\label{thm:no bdd repn for (w0, e)}
Let $X$ be a Banach space. There do not exist bounded operators $S,T \in \Bcal(X)$ such that $S$ is invertible, $T^n \neq 0$ for every $n \in \Nbb$, and
    \[
        ST = qTS.
    \]
\end{thm}

\begin{proof}
    Since $S$ is invertible, the open mapping theorem yields a constant $\lambda > 0$ such that
    \[
        \lambda \|\xi\| \leq \|S\xi\|,
        \qquad \forall\,\xi \in X.
    \]
    Consequently, for every $n \in \Nbb$ and $\xi \in X$, we have
    \[
        \lambda \|T^n\xi\|
        \leq \|ST^n\xi\|
        = \|q^n T^n S\xi\|
        \leq |q|^n \|T^n\|\,\|S\|\,\|\xi\|.
    \]
    Taking the supremum over all $\xi \in X$ with $\|\xi\| \leq 1$, we obtain
    \[
        \lambda \|T^n\|
        \leq |q|^n \|S\|\,\|T^n\|.
    \]
    Since $T^n \neq 0$ by assumption, we have $\|T^n\| > 0$, and hence
    \[
        \lambda \leq |q|^n \|S\|.
    \]
    Letting $n \to \infty$, we conclude that $\lambda = 0$, a contradiction.
\end{proof}

\begin{rmk}\label{rmk:no bdd repn for (w0, e)}
    Theorem~\ref{thm:no bdd repn for (w0, e)} is a special case of \cite[Theorem~3.7]{LeeVoigt2026}, applied to $SL_q(2,\Cbb)$ for $0 < q < 1$.

    Note that replacing $S$ by $S^{-1}$ and $q$ by $q^{-1}$, we get the result for $| q | > 1$.
\end{rmk}

For any bounded operator $T$ on a Banach space, denote its spectrum by $\sigma(T)$.

\begin{lem}\label{lem:spectra of bc in bounded representations}
    Let $\pi : \Ocal \rightarrow \Bcal(X)$ be a bounded representation. Then, we have
    \[
    \sigma(bc) \subseteq \{ - q^{2n+1} \mid n \in \Nbb \} \cup \{0\}.
    \]
\end{lem}
\begin{proof}
Note that
    \[
    \sigma(1 + q^{-1} bc) \setminus \{0\}
    = \sigma(da) \setminus \{0\}
    = \sigma(ad) \setminus \{0\}
    = \sigma(1 + q bc) \setminus \{0\}.
    \]
    By the spectral mapping theorem, this implies
    \[
    \sigma(bc) \setminus \{-q\}
    =
    q^2 \sigma(bc) \setminus \{-q\}.
    \]

    Let $0 \neq \lambda_0 \in \sigma(bc)$. If $\lambda_0 \neq -q$, then the preceding identity implies that there exists $\lambda_1 \in \sigma(bc)$ such that
    \[
    \lambda_0 = q^2 \lambda_1,
    \quad \text{i.e.,} \quad
    \lambda_1 = q^{-2}\lambda_0.
    \]
    If $\lambda_1 \neq -q$, then the same argument gives $\lambda_2 \in \sigma(bc)$ such that
    \[
    \lambda_2 = q^{-4}\lambda_0 \in \sigma(bc).
    \]
    Since $|q|^{-1}>1$, this process cannot continue indefinitely, as otherwise the spectrum $\sigma(bc)$ would be unbounded. Therefore, there exists $n \in \Nbb$ such that
    \[
    q^{-2n}\lambda_0 = -q.
    \]
    This proves the lemma.
\end{proof}

\begin{lem}\label{lem:a is surjective and d is injective}
    Let $\pi : \Ocal \rightarrow \Bcal(X)$ be a bounded representation. Then, $a$ acts surjectively and $d$ acts injectively on $X$.
\end{lem}
\begin{proof}
    By Lemma~\ref{lem:spectra of bc in bounded representations}, $ - q^{-1} \notin \sigma(bc)$,
    so
    \[
    ad = 1 + q bc = q ( q^{-1} + bc ) \in \Bcal(X)
    \]
    is invertible. In particular, $a$ is surjective and $d$ is injective.    
\end{proof}

\begin{lem}\label{lem:a has a nontrivial kernel}
    Let $\pi : \Ocal \rightarrow \Bcal(X)$ be a bounded representation such that
    \[
    \Ker (\pi) \cap \{ b^n \mid n \in \Nbb \} = \varnothing \quad \text{or} \quad \Ker (\pi) \cap \{ c^n \mid n \in \Nbb \} = \varnothing.
    \]
    Then,
    \[
    \Ker(a) \neq 0.
    \]
\end{lem}

\begin{proof}
    Suppose first that $\Ker (\pi) \cap \{ b^n \mid n \in \Nbb \} = \varnothing$.
    If $\Ker(a) = 0$, then $a$ is bijective. By assumption, $b^n \neq 0$ for every $n \in \Nbb$, and since $ab = q ba$, this contradicts Theorem~\ref{thm:no bdd repn for (w0, e)}.

    The case $\Ker (\pi) \cap \{ c^n \mid n \in \Nbb \} = \varnothing$ is handled in exactly the same way.
\end{proof}

Note that if $\Ker (\pi) \in \Spec_{(w_0, w_0)} ( \Ocal)$, then
\[
\Ker(\pi) \cap \{ b^m c^n \mid m , n \in \Nbb \} = \varnothing.
\]
and hence the assumptions in Lemma~\ref{lem:a has a nontrivial kernel} are automatically satisfied.

\begin{cor}\label{cor:bc has eigenvectors}
    Under the same assumptions of Lemma~\ref{lem:a has a nontrivial kernel}, there exists a sequence of nonzero vectors $(\xi_n)_{n \in \Nbb} \subseteq  X$ such that
    \[
    bc \, \xi_n = -q^{2n +1} \xi_n , \qquad n \in \Nbb.
    \]
\end{cor}
\begin{proof}
    Choose $0 \neq \xi_0 \in \Ker(a)$ and define
    \[
    \xi_n = d^n \xi_0, \qquad n \in \Nbb.
    \]
    These vectors are nonzero since $d$ is injective by Lemma~\ref{lem:a is surjective and d is injective}. Moreover, for $n \in \Nbb$,
    \[
    (1 + q^{-(2n+1)} bc) \xi_n
    =
    (1 + q^{-(2n+1)} bc) d^n \xi_0
    =
    d^n (1 + q^{-1} bc)\xi_0
    =
    d^n(da)\xi_0
    =
    0,
    \]
    which shows that $\xi_n$ is an eigenvector of $bc$ with eigenvalue $- q^{2n+1}$.
\end{proof}

Recall that an element $p$ of an algebra is called an \textit{idempotent} if $p^2 = p$. The set of idempotents carries a natural partial order given by
\[
p_1 \geq p_2
\quad \Longleftrightarrow \quad
p_1 p_2 = p_2 p_1 = p_2.
\]
We write $p_1 > p_2$ if $p_1 \geq p_2$ and $p_1 \neq p_2$.

\begin{thm}\label{thm:bounded representations of O(SLq(2,C))}
    Under the same assumptions of Lemma~\ref{lem:a has a nontrivial kernel}, there exists a sequence of nonzero idempotents $(p_n)_{n \in \Nbb } \subseteq \Bcal(X)$ such that $p_0 = 1$ and, for every $n \in \Nbb$,
    \begin{enumerate}
        \item $p_n > p_{n+1}$, $b \, p_n = p_n b$, and $c \, p_n = p_n c$;
        \item $a \, p_{n+1} = p_n a$ and $d \, p_n = p_{n+1} d $;
        \item $\Img ( 1- p_n ) = \Ker (p_n) = \Ker ( a^n )$ and $\Ker(1- p_n) = \Img(p_n) = \Img( d^n )$;
        \item $\Img(p_n - p_{n+1}) = \Img(p_n) \cap \Ker(p_{n+1})$ is the eigenspace of $bc$ corresponding to the eigenvalue $-q^{2n+1}$;
        \item $a : \Img ( p_{n+1} - p_{n+2} ) \xrightarrow[\cong]{} \Img( p_n - p_{n+1} )$ and $d : \Img ( p_{n} - p_{n+1} ) \xrightarrow[\cong]{} \Img( p_{n+1} - p_{n+2} )$.
    \end{enumerate}
\end{thm}

\begin{proof}
Set $p_0 = 1$, and let $n \geq 1$. Since $-q^{-(2n-1)} \notin \sigma(bc)$ by Lemma~\ref{lem:spectra of bc in bounded representations}, the operator $(1 + q^{2n-1} bc)$ is invertible. Define
    \[
    p_n = d^n \bigg( \prod_{1 \leq k \leq n} (1 + q^{2k-1} bc)^{-1} \bigg) a^n \in \Bcal(X).
    \]

    Since
    \[
    a^n d^n = a^{n-1} (1 + q bc )d^{n-1}
    = (1 + q^{2n-1} bc ) a^{n-1} d^{n-1}
    = \cdots
    = \prod_{1 \leq k \leq n} ( 1 + q^{2k - 1} bc),
    \]
    we obtain
    \[
    p_n ^2
    =
    d^n
    \bigg( \prod_{1 \leq k \leq n} (1 + q^{2k-1} bc)^{-1} \bigg)
    \bigg( \prod_{1 \leq k \leq n} (1 + q^{2k-1} bc) \bigg)
    \bigg( \prod_{1 \leq k \leq n} (1 + q^{2k-1} bc)^{-1} \bigg)
    a^n
    =
    p_n.
    \]
    Moreover,
    \begin{align*}
    p_n &p_{n+1} \\
    &=
    d^n
    \bigg( \prod_{1 \leq k \leq n} (1 + q^{2k-1} bc)^{-1} \bigg)
    \bigg( \prod_{1 \leq k \leq n} (1 + q^{2k-1} bc) \bigg)
    d
    \bigg( \prod_{1 \leq k \leq n+1} (1 + q^{2k-1} bc)^{-1} \bigg)
    a^{n+1} \\
    &=
    d^{n+1}
    \bigg( \prod_{1 \leq k \leq n+1} (1 + q^{2k-1} bc)^{-1} \bigg)
    a^{n+1}
    =
    p_{n+1},
    \end{align*}
    and similarly $p_{n+1} p_n = p_{n+1}$. Thus $(p_n)_{n \in \Nbb}$ is a decreasing sequence of idempotents, which commute with $b$ and $c$ by definition. That $p_n \neq p_{n+1}$ follows from Corollary~\ref{cor:bc has eigenvectors} and (4) proved below, whose proof only requires $p_n \geq p_{n+1}$. This proves (1).
    
    For (2), observe that
    \begin{align*}
    a p_{n+1} &= a d^{n+1} \bigg( \prod_{1 \leq k \leq n+1} ( 1 + q^{2k - 1} bc)^{-1} \bigg) a^{n+1} \\ &= (1 + q bc) d^{n} \bigg( \prod_{1 \leq k \leq n+1} ( 1 + q^{2k - 1} bc)^{-1} \bigg) a^{n+1} \\
    &= d^{n} \bigg( \prod_{1 \leq k \leq n} ( 1 + q^{2k - 1} bc)^{-1} \bigg) a^{n} a = p_{n} a.
    \end{align*}
    Similarly, one shows that $ d p_n = p_{n+1} d $, which proves (2).

    For (3), note that $a^n$ is surjective and $d^n$ is injective by Lemma~\ref{lem:a is surjective and d is injective}, while $(1+q^{2k-1} bc)^{-1}$ for each $1 \leq k \in \Nbb$ is bijective by Lemma~\ref{lem:spectra of bc in bounded representations}.

    For (4), observe first that, since $p_n \geq p_{n+1}$,
    \begin{align*}
    \Img(p_n - p_{n+1})
    &=
    \Img(p_n (1 - p_{n+1}))
    =
    \Img((1-p_{n+1}) p_n) \\
    &=
    \Img(p_n) \cap \Img(1-p_{n+1})
    =
    \Img(p_n) \cap \Ker(p_{n+1}).
    \end{align*}

    Now let $\xi \in \Img(p_n - p_{n+1})$. Since $\Ker(p_{n+1}) = \Ker(a^{n+1})$ by (3),
    \[
    d^n a^n ( 1 + q^{ - ( 2n + 1 ) } bc ) \xi
    =
    d^n (1 + q^{-1} bc) a^{n} \xi
    =
    d^n (da) a^n \xi
    =
    d^{n+1} a^{n+1} \xi
    =
    0.
    \]
    Since $d^n$ is injective,
    \[
    (1 + q^{-(2n+1)} bc) \xi \in \Ker(a^n) = \Ker(p_n).
    \]
    On the other hand, since $bc$ commutes with $p_n$ by (1),
    \[
    (1 + q^{-(2n+1)} bc) \xi
    \in
    \Img(p_n - p_{n+1})
    \subseteq
    \Img(p_n).
    \]
    Hence,
    \[
    (1 + q^{-(2n+1)} bc) \xi = 0,
    \qquad\text{i.e.,}\qquad
    bc \, \xi = -q^{2n+1} \xi.
    \]

    Conversely, let $\xi$ be an eigenvector of $bc$ with eigenvalue $-q^{2n+1}$. Since
    \[
    d^{n} a^{n}
    =
    d^{n-1} (1 + q^{-1} bc ) a^{n-1}
    =
    d^{n-1} a^{n-1} ( 1 + q^{- (2n-1)} bc )
    =
    \cdots
    =
    \prod_{1 \leq k \leq n} ( 1+ q^{-(2k-1)} bc),
    \]
    we have $d^{n+1} a^{n+1} \xi = 0$. Since $d$ is injective,
    \[
    \xi \in \Ker(a^{n+1}) = \Ker(p_{n+1}).
    \]
    Moreover, by the commutation relations, $a^n \xi$ is an eigenvector of $bc$ with eigenvalue $q^{-2n}(-q^{2n+1})=-q$. Therefore,
    \begin{align*}
    p_n \xi
    &=
    d^n
    \bigg( \prod_{1 \leq k \leq n} ( 1 + q^{2k -1} bc )^{-1} \bigg)
    a^n \xi \\
    &=
    d^{n}
    \bigg( \prod_{1 \leq k \leq n} ( 1 - q^{2k} )^{-1} \bigg)
    a^{n} \xi \\
    &=
    \bigg( \prod_{1 \leq k \leq n} ( 1 - q^{2k} )^{-1} \bigg)
    d^n a^n \xi \\
    &=
    \bigg( \prod_{1 \leq k \leq n} ( 1 - q^{2k} )^{-1} \bigg)
    \prod_{1 \leq k \leq n} ( 1+ q^{-(2k-1)} bc) \xi \\
    &=
    \bigg( \prod_{1 \leq k \leq n} ( 1 - q^{2k} )^{-1} \bigg)
    \prod_{1 \leq k \leq n} ( 1 - q^{2(n-k+1)} ) \xi
    =
    \xi,
    \end{align*}
    proving that $\xi \in \Img(p_n)$. Consequently,
    \[
    \xi \in \Ker(p_{n+1}) \cap \Img(p_n)
    =
    \Img(p_n - p_{n+1}).
    \]

For (5), note that (2) ensures that the restrictions are well defined, while (4), together with the relations
\[
ad = 1 + q bc, \qquad da = 1 + q^{-1} bc,
\]
implies that they are bijective.
\end{proof}

\subsection{Classification of topologically irreducible representations}\label{sec:Classification of top-irreps}

Let $P$ be the kernel of a top-irrep. Then $P$ is a prime ideal. By Theorem~\ref{thm:no bdd repn for (w0, e)}, we have
\[
P \in \Spec_{(e,e)} ( \Ocal ) \coprod \Spec_{(w_0, w_0)} ( \Ocal (SL_q (2,\Cbb)) ).
\]
We shall analyze the corresponding top-irreps stratum by stratum.

\subsubsection{Top-irreps with kernels in \texorpdfstring{$\Spec_{(e,e)} ( \Ocal )$}{Spec(e,e)}}

\begin{thm}\label{thm:top-irreps in the top stratum}
Let $\pi : \Ocal \rightarrow \Bcal(X)$ be a top-irrep such that
\[
\Ker(\pi) \in \Spec_{(e,e)} ( \Ocal ) = \{ \mathfrak{m}^\zeta \mid \zeta \in \Cbb^\times \} \coprod \big\{ (b,c) \big\}.
\]
If $\Ker(\pi) = \mathfrak{m}^\zeta$ for some $\zeta \in \Cbb^\times$, then
\[
\pi \cong_b \epsilon^\zeta.
\]
If $\Ker(\pi) = (b,c)$, then
\[
\pi \cong_b \pi_T \quad \text{for some } [(X,T)]_{\sim_b} \in C_\BISP.
\]
The representations $\pi_T$ are mutually boundedly inequivalent for distinct classes $[(X,T)]_{\sim_b}\in C_\BISP$.
\end{thm}

\begin{proof}
The first assertion follows immediately from the fact that
\[
\Ocal/ \mathfrak{m}^\zeta \cong \Cbb.
\]

For the second assertion, observe that
\[
\Cbb[z, z^{-1}] \cong \Ocal/ (b,c) \quad \text{via} \quad z \longmapsto a + (b,c).
\]
Thus, $\pi$ factors through a faithful top-irrep of $\Cbb[z,z^{-1}]$. The conclusion then follows from \eqref{eq:TopIrr(C[z,z inv])}--\eqref{eq:faithfulness of CBISP-irreps}.

The mutual inequivalence of the representations $\pi_T$ follows directly from the definition of $\sim_b$.
\end{proof}

\subsubsection{Top-irreps with kernels in \texorpdfstring{$\Spec_{(w_0,w_0)} ( \Ocal )$}{Spec(w0,w0)}}

\hfill

Now, let $\pi : \Ocal \rightarrow \Bcal(X)$ be a top-irrep such that
\[
\Ker(\pi) \in \Spec_{(w_0, w_0)} ( \Ocal ).
\]
In this case, Theorem~\ref{thm:bounded representations of O(SLq(2,C))} yields a strictly decreasing sequence of idempotents $(p_n)_{n \in \Nbb} \subseteq \Bcal(X)$ satisfying the properties listed there. Put
\begin{equation}\label{eq:spectral idempotents}
r_n : = p_n - p_{n+1} , \qquad n \in \Nbb
\end{equation}
and call $(r_n)_{n \in \Nbb}$ the \textit{spectral idempotents of $\pi$}.

\begin{prop}\label{prop:properties of spectral subspaces}
Define the \textbf{spectral subspaces of $\pi$} by
\[
X_n := \Img(r_n), \qquad n \in \Nbb.
\]
Then, for every $n \in \Nbb$,
\begin{enumerate}
    \item $X_n$ is invariant under the actions of $b$ and $c$;
    \item $X_n$ is the eigenspace of $bc$ corresponding to the eigenvalue $-q^{2n+1}$;
    \item $a: X_{n+1} \xrightarrow[\cong]{} X_n $ and $ d : X_n \xrightarrow[\cong]{} X_{n+1}$;
    \item $\displaystyle X = \overline{ \bigoplus_{n \in \Nbb} X_n }.$
\end{enumerate}
\end{prop}

\begin{proof}
Statements~(1)--(3) follow directly from Theorem~\ref{thm:bounded representations of O(SLq(2,C))}, while (4) follows from the same theorem together with the topological irreducibility of $\pi$.
\end{proof}

Since $\dim(X_n)$ is independent of $n$, we call this common dimension the \textit{spectral rank} of $\pi$ and denote it by $\Specrk(\pi)$. By topological irreducibility,
\[
    \Specrk(\pi) \in \Nbb \cup \{\infty\},
\]
where $\infty$ denotes the case in which the spaces $X_n$ are separable and infinite-dimensional.

Proposition~\ref{prop:properties of spectral subspaces} suggests that the top-irrep $\pi$ is determined by the actions of $b$ and $c$ on the spectral subspaces $X_n$. Accordingly, for each $n \in \Nbb$, we write
\[
b_n := b|_{X_n} , \qquad  c_n := c|_{X_n}.
\]
Note that, for each $n \in \Nbb$,
\begin{align*}
d^n b_0 a^n |_{X_n}
= q^{-n} b_n d^n a^n |_{X_n}
&= q^{-n} b_n d^{n-1} (1 + q^{-1} bc ) a^{n-1} |_{X_n}  \\
&= q^{-n} (1 - q^2) b_n d^{n-1} a^{n-1} |_{X_n} \\
&= \cdots \\
&= q^{-n} \prod_{1 \leq k \leq n} ( 1 - q^{2k} ) b_n.
\end{align*}
An analogous calculation for $c_n$ therefore yields
\begin{equation}\label{eq:action of b, c on eigenspaces}
b_n =q^n \prod_{1 \leq k \leq n} (1 - q^{2k})^{-1} d^n b_0 a^n |_{X_n} , \quad
c_n =q^n \prod_{1 \leq k \leq n} (1 - q^{2k})^{-1} d^n c_0 a^n |_{X_n} , \quad n \in \Nbb.
\end{equation}

\begin{thm}\label{thm:top-irreps in the bottom stratum}
Let $\pi : \Ocal \rightarrow \Bcal(X)$ be a top-irrep such that
\[
\Ker(\pi) \in \Spec_{(w_0,w_0)} ( \Ocal ) = \{ P^\zeta \mid \zeta \in \Cbb^\times \} \coprod \{ 0 \},
\]
and let $(X_n)_{n \in \Nbb}$ be the spectral subspaces of $\pi$.

If $\Ker(\pi) = P^\zeta$ for some $\zeta \in \Cbb^\times$, then $\Specrk(\pi) = 1$. Moreover, for each $n \in \Nbb$, one can choose a nonzero vector $e_n \in X_n$ such that the restriction of $\pi$ to the dense invariant subspace
\[
\Span_\Cbb \{ e_n \mid n \in \Nbb \} \subseteq X
\]
is equivalent to $\pi^+ _{ \zeta , \pm \eta^{-1} }$ from Theorem~\ref{thm:irreps of O(SLq(2,C)) corresponding to homogeneous Joseph strata}.

If $\Ker(\pi) = 0$, then $\Specrk(\pi) = \infty$ and
\[
[( X_0 , c_0 ) ]_{\sim_b} \in C_\BISP.
\]
\end{thm}

\begin{proof}
First, suppose that $\Ker(\pi) = P^\zeta$ for some $\zeta \in \Cbb^\times$, and fix $\eta \in \Cbb^\times$ such that $\zeta = \eta^2$. Since $b= -q \zeta c$, we have, by part~(2) of Proposition~\ref{prop:properties of spectral subspaces},
\[
c_n ^2 = \zeta^{-1} q^{2n} \id_{X_n}, \qquad n \in \Nbb.
\]

Suppose that $c_n \neq \pm \eta^{-1} q^{n} \id_{X_n}$ for every $n \in \Nbb$. Then
\[
s_n:=\frac{ \id_{X_n} + \eta q^{-n} c_n }{2} \in \Bcal(X_n)
\]
is an idempotent distinct from both $0$ and $\id_{X_n}$. Hence, the closed subspace
\[
S_n:=\Img(s_n)\subseteq X_n
\]
satisfies
\[
0 \subsetneqq S_n \subsetneqq X_n.
\]
Consider
\[
S := \overline{ \bigoplus_{n \in \Nbb} S_n } \subseteq X.
\]
By construction, $S$ is invariant under $b$ and $c$. Moreover, for every $n \in \Nbb$,
\[
a s_{n+1}
=
a \frac{ \id_{X_{n+1}} + \eta q^{-(n+1)} c_{n+1} }{2}
=
\frac{ \id_{X_n} + \eta q^{-n} c_n }{2} \, a|_{S_{n+1}}
=
s_n a|_{S_{n+1}},
\]
and
\[
d s_n
=
d \frac{ \id_{X_n} + \eta q^{-n} c_n }{2}
=
\frac{ \id_{X_{n+1}} + \eta q^{-(n+1)} c_{n+1} }{2} \, d|_{S_n}
=
s_{n+1} d|_{S_n}.
\]
Thus, $S$ is a nonzero closed invariant subspace, and topological irreducibility gives $S=X$. But, then, for any $n \in \Nbb$,
\begin{align*}
0 \neq (\id_{X_n}-s_n)(X_n)
=
(\id_{X_n}-s_n)r_n(X) &=
(\id_{X_n}-s_n)r_n(S) \\
&\subseteq
\overline{\bigoplus_{k \in \Nbb}
(\id_{X_n}-s_n)r_n(S_k)} \\
&=
(\id_{X_n}-s_n)(S_n)
=
0,
\end{align*}
a contradiction.

Therefore, for some $N \in \Nbb$, we have either $c_N = \eta^{-1} q^N \id_{X_N}$ or $c_N = - \eta^{-1} q^N \id_{X_N}$, which we express as
\[
c_N = \pm \eta^{-1} q^{N} \id_{X_N}.
\]
Choose a nonzero vector $e_N \in X_N$ and define
\[
e_n =
\begin{cases}
\displaystyle a^{N - n} e_N, & 0 \leq n < N, \\[1ex]
\displaystyle \prod_{N+1 \leq k \leq n} ( 1 - q^{2k} )^{-1} d^{n - N} e_N, & N < n.
\end{cases}
\]
Using the commutation relations \eqref{eq:defining relation for O(SLq(2,C))}, one checks that, for every $n \in \Nbb$,
\begin{align}\label{eq:model top-irrep}
&a e_n = e_{n-1} , 
\qquad
&&b e_n = \mp \eta q^{n+1} e_n ,
\\
&c e_n = \pm \eta^{-1} q^n e_n , \qquad 
&&d e_n = ( 1 - q^{2(n+1)} ) \, e_{n+1}, \nonumber
\end{align}
where $e_{-1} = 0$. Hence,
\[
\Span_\Cbb \{ e_n \mid n \in \Nbb \} \subseteq X
\]
is a nonzero invariant subspace and is therefore dense in $X$. Consequently,
\[
X_n
=
r_n (X)
\subseteq
\overline{\bigoplus_{k \in \Nbb} r_n ( \Cbb e_k ) }
=
\Cbb e_n, \qquad n \in \Nbb.
\]
Thus, $\Specrk(\pi) = 1$. Moreover, \eqref{eq:model top-irrep} is precisely the description of $\pi^+ _{ \zeta , \pm \eta^{-1} }$ from Theorem~\ref{thm:irreps of O(SLq(2,C)) corresponding to homogeneous Joseph strata}.

Now suppose that $\Ker(\pi) = 0$. Assume, towards a contradiction, that $\Specrk(\pi) < \infty$. Since $b_0 c_0 = c_0 b_0$ on the finite-dimensional complex vector space $X_0$, there exists a unit simultaneous eigenvector $e_0 \in X_0$ for $b_0$ and $c_0$. Since
\[
0 \neq b_0 e_0, c_0 e_0 \in \Cbb e_0,
\]
there exists $\zeta \in \Cbb^\times$ such that
\[
b_0 e_0 = - q \zeta c_0 e_0.
\]
Choose $\eta \in \Cbb^\times$ such that $\zeta = \eta^2$. Since
\[
- q e_0 = c_0 b_0 e_0 = -q \zeta c_0^2 e_0,
\]
it follows that
\[
c_0 e_0 = \pm \eta^{-1} e_0.
\]
For $1 \leq n \in \Nbb$, let
\[
e_n = \prod_{1 \leq k \leq n} ( 1- q^{2k} )^{-1} d^n e_0.
\]
Using \eqref{eq:action of b, c on eigenspaces} and the commutation relations \eqref{eq:defining relation for O(SLq(2,C))}, one checks that \eqref{eq:model top-irrep} holds with respect to $\{e_n \mid n \in \Nbb \}$. In particular, this implies that
\[
b e_n = - q \zeta c \, e_n
\]
for all $n \in \Nbb$, and
\[
\Span_\Cbb \{ e_n \mid n \in \Nbb \} \subseteq X
\]
is a nonzero invariant subspace.
By topological irreducibility, it is dense in $X$ and hence we have
\[
b = -q \zeta c
\]
on all of $X$. It follows that
\[
\Ker(\pi) \supseteq P^\zeta \neq 0,
\]
contradicting $\Ker(\pi) = 0$. Thus,
\[
\Specrk(\pi) = \dim(X_0) = \infty.
\]

Finally, let $0 \neq M_0 \subseteq X_0$ be a closed subspace invariant under both $c_0$ and $c_0 ^{-1} = - q^{-1} b_0$. We show that $M_0 = X_0$, thereby proving
\[
[ (X_0 , c_0 ) ]_{\sim_b} \in C_{\BISP}.
\]
For each $n \in \Nbb$, set
\[
M_n = d^n ( M_0 ) \subseteq X_n.
\]
Since $d^n$ restricts to an invertible bounded linear map from $X_0$ onto $X_n$, each $M_n$ is a nonzero closed subspace of $X_n$. By \eqref{eq:action of b, c on eigenspaces} and the invariance of $M_0$ under $b_0$ and $c_0$, the subspace $M_n$ is invariant under $b_n$ and $c_n$. It follows from \eqref{eq:basis of O(SLq(2,C))} and the commutation relations that
\[
M:=\overline{ \bigoplus_{n \in \Nbb} M_n } \subseteq X
\]
is a nonzero closed invariant subspace. Hence, by topological irreducibility, $M=X$. Therefore,
\[
X_0
=
r_0(X)
=
r_0(M)
\subseteq
\overline{\bigoplus_{n \in \Nbb}r_0(M_n)}
=
M_0.
\]
Thus $M_0=X_0$, as required.
\end{proof}

\subsubsection{Top-irreps with kernels of the form \texorpdfstring{$P^\zeta$}{Pzeta}}\label{sec:Top-irreps with kernels of the form Pzeta}

\hfill

We now examine in more detail the top-irreps whose kernel is of the form $P^\zeta$. Throughout, fix $\zeta, \eta \in \Cbb^\times$ such that $\zeta = \eta^2$. Recall that $\Dcal_0 ^+$ is an infinite-dimensional vector space with basis $\{e_n \mid n \in \Nbb \}$ on which the two inequivalent weight irreps $\pi^+ _{\zeta , \pm \eta^{-1}}$ with kernel $P^\zeta$ are defined; see Theorem~\ref{thm:irreps of O(SLq(2,C)) corresponding to homogeneous Joseph strata}. Theorem~\ref{thm:top-irreps in the bottom stratum} suggests introducing the following terminology.

\begin{defn}\label{defn:completion-1}
Let $X$ be a Banach space completion of $\Dcal_0^+$ such that, for every $f\in\Ocal$, the operator $\pi_{\zeta,\pm\eta^{-1}}^+(f)$ extends to a bounded linear operator on $X$, and suppose that these extensions define a top-irrep. We denote the resulting top-irrep by
\[
\pi^X_{\zeta,\pm\eta^{-1}}
:
\Ocal
\longrightarrow
\Bcal(X)
\]
and call it a \textbf{top-irrep completion of $\pi_{\zeta,\pm\eta^{-1}}^+$}. By abuse of terminology, we also refer to its representation space $X$ as a top-irrep completion of $\pi^+ _{\zeta , \pm \eta^{-1}}$.
\end{defn}

The topological irreducibility assumption in Definition~\ref{defn:completion-1} cannot be omitted: bounded extendability of the algebraic representation alone does not imply topological irreducibility; see Proposition~\ref{prop:bounded extension need not be top-irreducible}.

Note that, by the definition of a top-irrep completion, each $\pi^X_{\zeta,\pm\eta^{-1}}(f)$ is the bounded extension of
$\pi^+_{\zeta,\pm\eta^{-1}}(f)$ from the dense subspace $\Dcal_0^+$ to $X$. Hence,
\[
\Ker\big(\pi^X_{\zeta,\pm\eta^{-1}}\big)
=
\Ker\big(\pi^+_{\zeta,\pm\eta^{-1}}\big) = P^\zeta.
\]

The following proposition shows that the procedure used in Theorem~\ref{thm:top-irreps in the bottom stratum}, namely, taking the algebraic direct sum of the spectral subspaces of $\pi^X_{\zeta,\pm\eta^{-1}}$ and restricting the representation to the resulting dense invariant subspace, recovers the original algebraic representation $\pi^+_{\zeta,\pm\eta^{-1}}$.

\begin{prop}\label{prop:spectral idempotents agree with the core-1}
Let $X$ be a top-irrep completion of $\pi^+_{\zeta,\pm\eta^{-1}}$, and let $(X_n)_{n\in\Nbb}$ be the spectral subspaces of $\pi^X_{\zeta,\pm\eta^{-1}}$. Then
\[
X_n=\Cbb e_n,
\qquad
n\in\Nbb.
\]
In other words, the spectral subspaces of $\pi^X_{\zeta,\pm\eta^{-1}}$ are precisely the one-dimensional subspaces $\Cbb e_n$.
\end{prop}

\begin{proof}
By Theorem~\ref{thm:top-irreps in the bottom stratum}, the spectral subspaces have dimension~$1$. Hence, part~(2) of Proposition~\ref{prop:properties of spectral subspaces} implies that
\[
X_n = \Cbb e_n,
\qquad
n\in\Nbb.
\]
\end{proof}

\begin{prop}\label{prop:bounded equivalence btw completions-1}
Let $X$ and $Y$ be two top-irrep completions of $\pi_{\zeta,\pm\eta^{-1}}^+$. Then $\pi^X _{\zeta , \pm \eta^{-1}}\cong_b \pi^Y _{\zeta , \pm \eta^{-1}}$ if and only if there exists a bounded linear isomorphism $U:X\rightarrow Y$ such that
\[
Ue_n=e_n,
\qquad
n\in\Nbb.
\]
\end{prop}

\begin{proof}
The ``if'' direction follows immediately from \eqref{eq:model top-irrep}.

Conversely, suppose that $S:X\rightarrow Y$ is an invertible bounded linear map that intertwines $\pi^X_{\zeta,\pm\eta^{-1}}$ and $\pi^Y_{\zeta,\pm\eta^{-1}}$. By Proposition~\ref{prop:spectral idempotents agree with the core-1}, $\Cbb e_0$ is the eigenspace corresponding to the eigenvalue $-q$ of both $\pi^X_{\zeta,\pm\eta^{-1}}(bc)$ and $\pi^Y_{\zeta,\pm\eta^{-1}}(bc)$. Hence,
\[
S(\Cbb e_0)=\Cbb e_0,
\]
so $Se_0=\lambda e_0$ for some $0\neq\lambda\in\Cbb$. Intertwining the action of $d$ then yields
\[
Se_n=\lambda e_n,
\qquad
n\in\Nbb.
\]
Therefore,
\[
U:=\lambda^{-1}S:X\rightarrow Y
\]
is a bounded linear isomorphism satisfying $Ue_n=e_n$ for all $n\in\Nbb$.
\end{proof}

\begin{defn}\label{defn:bounded equivalence btw completions-1}
Let $X$ and $Y$ be two top-irrep completions of $\pi^+_{\zeta,\pm\eta^{-1}}$. We say that $X$ and $Y$ are \textbf{boundedly equivalent} if the equivalent conditions of Proposition~\ref{prop:bounded equivalence btw completions-1} are satisfied. In this case, we write
\[
X\cong_b Y.
\]

Let $\Xfrak_{\zeta,\pm\eta^{-1}}^1$ denote the set of bounded equivalence classes of top-irrep completions of $\pi_{\zeta,\pm\eta^{-1}}^+$. As before, the Banach--Mazur theorem shows that $\Xfrak_{\zeta,\pm\eta^{-1}}^1$ is indeed a set.
\end{defn}

The first statement of Theorem~\ref{thm:top-irreps in the bottom stratum}, together with the preceding discussion of top-irreps with kernels of the form $P^\zeta$, yields the following classification.

\begin{thm}\label{thm:top-irreps associated with Pzeta}
Let $\zeta , \eta \in \Cbb^\times$ satisfy $\zeta = \eta^2$. Then the top-irreps with kernel $P^\zeta$ are precisely the top-irrep completions of $\pi^+_{\zeta,\eta^{-1}}$ and $\pi^+_{\zeta,-\eta^{-1}}$, namely,
\[
\big\{ \pi^X_{\zeta,\eta^{-1}}
\;\big|\;
[X]_{\cong_b} \in \Xfrak^1_{\zeta,\eta^{-1}} \big\}
\coprod
\big\{ \pi^X_{\zeta,-\eta^{-1}}
\;\big|\;
[X]_{\cong_b} \in \Xfrak^1_{\zeta,-\eta^{-1}} \big\}.
\]
Moreover, representations corresponding to distinct parameters are mutually boundedly inequivalent.
\end{thm}

Suppose $ - 1 < q < 1 $ and $q \neq 0$. Rescale each basis vector $e_n$ of $\Dcal_0 ^+$ by multiplying it by the factor
\[
(1 - q^{2n})^{\frac{1}{2}} (1 - q^{2(n-1)} )^{\frac{1}{2}} \cdots (1 - q^2 )^\frac{1}{2}.
\]
With respect to the rescaled basis $\{e_n \mid n \in \Nbb \}$, the actions of $\pi^+ _{\zeta , \pm \eta^{-1}}$ \eqref{eq:model top-irrep} become
\begin{align*}
& a e_n = (1 - q^{2n})^\frac{1}{2} e_{n-1} , 
\qquad
&& b e_n = \mp \eta q^{n+1} e_n ,
\\
& c e_n = \pm \eta^{-1} q^n e_n , \qquad 
&& d e_n = ( 1 - q^{2(n+1)} )^\frac{1}{2} \, e_{n+1}, \nonumber
\end{align*}
where $e_{-1} = 0$. These are precisely the representations appearing in \cite{Woronowicz1987} when $\zeta$ is an element of the unit circle $\Tbb \subseteq \Cbb^\times$. There, the representation space $\Dcal_0 ^+$ is completed to the Hilbert space $\ell^2 (\Nbb)$ that has $\{e_n \mid n \in \Nbb\}$ as its standard orthonormal basis, on which $ \pi^+ _{\zeta , \pm \eta^{-1}} $ is completed to become a top-irrep.

However, the standard $\ell^2(\Nbb)$-completion is far from being the only completion of $\Dcal_0^+$ on which these formulas define top-irreps. For example, for every $1\leq p<\infty$ with $p \neq 2$, the completion $\ell^p(\Nbb)$ with respect to the standard basis gives such a top-irrep, which cannot be boundedly equivalent to the one on $\ell^2(\Nbb)$. More remarkably, even if we restrict ourselves to Hilbert space completions, there are uncountably many boundedly inequivalent choices; see Proposition~\ref{prop:continuum of mutually inequivalent top-irreps} below.

Given the complexity of classifying separable Banach spaces up to isomorphism \cite{FerencziLouveauRosendal2009}, it seems unrealistic to expect an elementary parametrization of the set $\Xfrak^1_{\zeta,\pm\eta^{-1}}$.

\subsubsection{Top-irreps with trivial kernel}

\hfill

We now turn to the top-irreps whose kernel is $0$.
Let $[(E_0,T)]_{\sim_b}\in C_{\BISP}$. For each $1\leq n\in\Nbb$, let $E_n:=E_0$, and consider the algebraic direct sum
\[
E:=\bigoplus_{n\in\Nbb}E_n.
\]
Define linear operators $L,R,Q\in\End_\Cbb(E)$ by
\[
L\big((\xi_n)_{n\in\Nbb}\big)
=
(\xi_{n+1})_{n\in\Nbb},
\qquad
R\big((\xi_n)_{n\in\Nbb}\big)
=
(\xi_{n-1})_{n\in\Nbb},
\qquad
Q\big((\xi_n)_{n\in\Nbb}\big)
=
(q^n\xi_n)_{n\in\Nbb},
\]
for $(\xi_n)_{n\in\Nbb}\in E$, where $\xi_{-1}=0$. These definitions give
\begin{equation}\label{eq:commutation relations for L R Q}
L Q = q QL, \qquad LR = \id_E, \qquad RL = \id_E - P_{E_0},
\end{equation}
where $P_{E_0} \in \End_\Cbb(E)$ is the projection onto $E_0$.

By definition, $T\in\Bcal(E_0)^\times$. Set
\[
B_0:=-qT^{-1},
\qquad
C_0:=T\in\Bcal(E_0),
\]
and, for $1\leq n\in\Nbb$, define
\[
B_n := Q R^n B_0 L^n|_{E_n},
\qquad
C_n := Q R^n C_0 L^n|_{E_n} \in \Bcal(E_n).
\]
Define $A,B,C,D\in\End_\Cbb(E)$ by
\begin{align*}
&A:=L, &&B:=\bigoplus_{n\in\Nbb}B_n,\\
&C:=\bigoplus_{n\in\Nbb}C_n, &&D:=(1-Q^2)R.
\end{align*}

We verify the relations \eqref{eq:defining relation for O(SLq(2,C))} by restricting the operators to each $E_n$. First,
\[
AB|_{E_0}=0=qBA|_{E_0},
\]
while, for $1\leq n\in\Nbb$,
\begin{align*}
AB|_{E_n}
=
LQR^nB_0L^n|_{E_n}
&=
qQLR^nB_0L^n|_{E_n}\\
&=
qQR^{n-1}B_0L^n|_{E_n}\\
&=
q\big(QR^{n-1}B_0L^{n-1}|_{E_{n-1}}\big)L|_{E_n}\\
&=
qBA|_{E_n}.
\end{align*}
Hence,
\[
AB=qBA.
\]
Similarly, one obtains
\[
AC=qCA,
\qquad
BD=qDB,
\qquad
CD=qDC.
\]

Moreover, by construction,
\[
B_n C_n = -q^{2n+1} = C_n B_n,
\qquad n\in\Nbb,
\]
and therefore
\[
B C = - q Q^2 = C B.
\]
Finally, using \eqref{eq:commutation relations for L R Q} and the preceding identity, we obtain
\[
A D = ( 1 - q^2 Q^2 ) L R = 1 + q B C,
\qquad
D A = ( 1 - Q^2 ) R L = (1 + q^{-1} B C)
\]
since $(1 + q^{-1} BC) P_{E_0} = 0$.
Thus, these operators satisfy the defining relations of $\Ocal$ and hence determine a representation
\begin{equation}\label{eq:model top-irrep: trivial kernel}
\Pi_T:
\Ocal
\longrightarrow
\End_\Cbb(E),
\qquad
\begin{pmatrix} a & b \\ c & d \end{pmatrix}
\longmapsto
\begin{pmatrix} A & B \\ C & D \end{pmatrix}.
\end{equation}

\begin{prop}\label{prop:Pi_T is faithful}
We have
\[
\Ker(\Pi_T) = 0.
\]
\end{prop}

\begin{proof}
By \eqref{eq:basis of O(SLq(2,C))}, it suffices to prove that the operators
\[
\{ A^n B^m C^k \mid n,m,k \in \Nbb \}
\cup
\{ D^n B^m C^k \mid n,m,k \in \Nbb , \, 1 \leq n \}
\subseteq \End_\Cbb(E)
\]
are linearly independent.

Suppose that
\[
\sum_{n,m,k \in \Nbb} \lambda_{n,m,k} A^n B^m C^k
+
\sum_{n,m,k \in \Nbb} \mu_{n,m,k} D^n B^m C^k
= 0
\]
for some finitely supported families $\lambda_{n,m,k}, \, \mu_{n,m,k}\in\Cbb$, where $\mu_{0,m,k}=0$. Choose $l\in\Nbb$ sufficiently large and apply this identity to an arbitrary $\xi\in E_l$. Since
\[
A^n(E_l)\subseteq E_{l-n},
\qquad
D^n(E_l)\subseteq E_{l+n},
\]
and the relevant restrictions of $A^n$ and $D^n$ are injective, the distinct direct-summand components give, for every $n$,
\[
\sum_{m,k\in\Nbb}\lambda_{n,m,k}B^mC^k|_{E_l}=0,
\qquad
\sum_{m,k\in\Nbb}\mu_{n,m,k}B^mC^k|_{E_l}=0
\]
for all sufficiently large $l$.

By construction,
\[
B_l=-q^{l+1}R^lT^{-1}L^l|_{E_l},
\qquad
C_l=q^lR^lTL^l|_{E_l}.
\]
Since $L^l:E_l\rightarrow E_0$ is surjective and $R^l:E_0 \rightarrow E_l$ is injective, the preceding identities imply
\[
\sum_{m,k\in\Nbb}
\lambda_{n,m,k}(-q)^m q^{l(m+k)}T^{k-m}=0
\quad \text{and} \quad
\sum_{m,k\in\Nbb}
\mu_{n,m,k}(-q)^m q^{l(m+k)}T^{k-m}=0
\]
for all sufficiently large $l$.

Grouping the terms according to $r=m+k$ and using the linear independence of the characters $l\mapsto q^{rl}$, we obtain, for every $n,r\in\Nbb$,
\[
\sum_{m+k=r}
\lambda_{n,m,k}(-q)^mT^{k-m}=0,
\qquad
\sum_{m+k=r}
\mu_{n,m,k}(-q)^mT^{k-m}=0.
\]
For fixed $r=m+k$, the integers $k-m$ are pairwise distinct. Hence, by the linear independence of
\[
\{T^j\mid j\in\Zbb\}\subseteq\Bcal(E_0)
\]
from \eqref{eq:faithfulness of CBISP-irreps}, we conclude that
\[
\lambda_{n,m,k}=\mu_{n,m,k}=0,
\qquad
n,m,k\in\Nbb.
\]
\end{proof}

\begin{defn}\label{defn:completion of Pi_T}
Let $X$ be a Banach space completion of $E$ such that, for each $n$, the canonical inclusion of $E_n$, endowed with the given norm of $E_0$, is a Banach space isomorphism onto its image in $X$, and, for every $f\in\Ocal$, the operator $\Pi_T(f)$ extends to a bounded linear operator on $X$. Suppose, moreover, that these extensions define a top-irrep. We denote the resulting representation by
\[
\Pi_T^X:
\Ocal
\longrightarrow
\Bcal(X).
\]
We call $\Pi_T^X$ an \textbf{top-irrep completion of $\Pi_T$} and, by abuse of terminology, also refer to its representation space $X$ as a top-irrep completion of $\Pi_T$.
\end{defn}

As before, the topological irreducibility assumption in Definition~\ref{defn:completion of Pi_T} cannot in general be omitted; cf.\ Proposition~\ref{prop:bounded extension need not be top-irreducible}.

Moreover, by the definition of a top-irrep completion,
\[
\Ker(\Pi^X_T)
=
\Ker(\Pi_T)
=
0.
\]

The following proposition shows that the procedure used in Theorem~\ref{thm:top-irreps in the bottom stratum}, namely, taking the algebraic direct sum of the spectral subspaces of $\Pi^X_T$ and restricting the representation to the resulting dense invariant subspace, recovers the original algebraic representation $\Pi_T$.

\begin{prop}\label{prop:spectral idempotents agree with the core-infty}
Let $X$ be a top-irrep completion of $\Pi_T$, and let $(X_n)_{n\in\Nbb}$ be the spectral subspaces of $\Pi^X_T$. Then
\[
X_n=E_n,
\qquad
n\in\Nbb.
\]
In other words, the spectral subspaces of $\Pi^X_T$ are precisely the closed subspaces $E_n$.
\end{prop}

\begin{proof}
Let $(r_n)_{n\in\Nbb}$ be the spectral idempotents of $\Pi^X_T$. By construction, every nonzero element of $E_n$ is an eigenvector of $\Pi^X_T(bc)$ with eigenvalue $-q^{2n+1}$. Hence, by part~(2) of Proposition~\ref{prop:properties of spectral subspaces},
\[
E_n = r_n(E),
\qquad
n\in\Nbb.
\]

Since $E$ is dense in $X$, so is $r_n(E)$ in $r_n(X) = X_n$. Thus $E_n$ is dense in $X_n$. On the other hand, $E_n$ is closed in $X$ by assumption. Therefore,
\[
X_n=E_n,
\qquad
n\in\Nbb.
\]
\end{proof}

Let $[(E_0,T)]_{\sim_b},\,[(F_0,S)]_{\sim_b}\in C_\BISP$, and construct the faithful representations
\[
\Pi_T:\Ocal\longrightarrow\End_\Cbb(E),
\qquad
\Pi_S:\Ocal\longrightarrow\End_\Cbb(F)
\]
as at the beginning of this subsubsection, where
\[
E:=\bigoplus_{n\in\Nbb}E_n,
\qquad
F:=\bigoplus_{n\in\Nbb}F_n,
\]
with $E_n:=E_0$ and $F_n:=F_0$ for $n\in\Nbb$. Denote the corresponding shift and diagonal operators by
\[
L_E,R_E,Q_E\in\End_\Cbb(E),
\qquad
L_F,R_F,Q_F\in\End_\Cbb(F).
\]

\begin{prop}\label{prop:bounded equivalence btw completions-infty}
Let $X$ and $Y$ be top-irrep completions of $\Pi_T$ and $\Pi_S$, respectively. Then
\[
\Pi_T^X\cong_b\Pi_S^Y
\]
if and only if there exists a bounded linear isomorphism
$U_0:E_0\rightarrow F_0$ satisfying
\[
U_0T=SU_0
\]
such that the linear map
\begin{equation}\label{eq:direct sum of copies of U0}
U:\bigoplus_{n\in\Nbb}E_n\longrightarrow
\bigoplus_{n\in\Nbb}F_n,
\qquad
(\xi_n)_{n\in\Nbb}\longmapsto
(U_0\xi_n)_{n\in\Nbb},
\end{equation}
extends to a bounded linear isomorphism from $X$ onto $Y$.

In particular, $\Pi_T^X\cong_b\Pi_S^Y$ implies $(E_0,T) \sim_b (F_0,S) $.
\end{prop}

\begin{proof}
Suppose first that
\[
U:X\longrightarrow Y
\]
is a bounded linear isomorphism intertwining $\Pi_T^X$ and $\Pi_S^Y$. By Proposition~\ref{prop:spectral idempotents agree with the core-infty} and part~(2) of Proposition~\ref{prop:properties of spectral subspaces}, $E_n$ and $F_n$ are the eigenspaces of $\Pi_T^X(bc)$ and $\Pi_S^Y(bc)$, respectively, corresponding to the eigenvalue $-q^{2n+1}$. Hence,
\[
U(E_n)=F_n,
\qquad n\in\Nbb.
\]
Put
\[
U_n:=U|_{E_n}:E_n\longrightarrow F_n, \qquad n \in \Nbb.
\]
Restricting the intertwining relation for $c$ to $E_0$ gives
\[
U_0T=SU_0.
\]
Moreover, since $U \Pi_T ^X (a) = \Pi_T ^Y (a) U$ implies
\[
UL_E=L_FU \quad \text{and} \quad UR_E = R_F U,
\]
we obtain
\[
U_n
=
R_F^nU_0L_E^n|_{E_n},
\qquad n\in\Nbb.
\]
Thus, under the canonical identifications $E_n\cong E_0$ and $F_n\cong F_0$, the restriction of $U$ to every summand is given by the same operator $U_0$. Hence $U$ is precisely the extension of the map in \eqref{eq:direct sum of copies of U0}.

Conversely, suppose that there exists a bounded linear isomorphism
$U_0:E_0\rightarrow F_0$ satisfying
\[
U_0T=SU_0
\]
such that the map in \eqref{eq:direct sum of copies of U0} extends to a bounded linear isomorphism $U:X\rightarrow Y$. By construction,
\[
UL_E=L_FU,
\qquad
UR_E=R_FU,
\qquad
UQ_E=Q_FU
\]
on $E$. Hence,
\[
U\Pi_T^X(a)=\Pi_S^Y(a)U
\]
and
\[
U\Pi_T^X(d)
=
U(1-Q_E^2)R_E
=
(1-Q_F^2)R_FU
=
\Pi_S^Y(d)U
\]
on $E$.

For $n\in\Nbb$, let $U_n:=U|_{E_n}$. Then
\[
U_n=R_F^nU_0L_E^n|_{E_n}.
\]
Using
\[
\Pi_T^X(c)|_{E_n}
=
q^nR_E^nTL_E^n|_{E_n}
\]
and $U_0T=SU_0$, we obtain
\begin{align*}
U_n\Pi_T^X(c)|_{E_n}
=
q^nR_F^nU_0TL_E^n|_{E_n}=
q^nR_F^nSU_0L_E^n|_{E_n}=
\Pi_S^Y(c)|_{F_n}U_n.
\end{align*}
Since $U_0T^{-1}=S^{-1}U_0$, the same argument gives
\[
U_n\Pi_T^X(b)|_{E_n}
=
\Pi_S^Y(b)|_{F_n}U_n.
\]
Thus $U$ intertwines the actions of all four generators on $E$, and hence
\[
U\Pi_T^X(f)=\Pi_S^Y(f)U,
\qquad
f\in\Ocal,
\]
on $E$. Since $E$ is dense in $X$ and all the operators involved are bounded, the equality extends to $X$. Therefore,
\[
\Pi_T^X\cong_b\Pi_S^Y.
\]
\end{proof}

\begin{defn}\label{defn:bounded equivalence btw completions-infty}
Let $[(E_0,T)]_{\sim_b},\,[(F_0,S)]_{\sim_b}\in C_\BISP$, and let $X$ and $Y$ be top-irrep completions of $\Pi_T$ and $\Pi_S$, respectively. We say that $X$ and $Y$ are \textbf{boundedly equivalent} if the equivalent conditions of Proposition~\ref{prop:bounded equivalence btw completions-infty} are satisfied. In this case, we write
\[
X\cong_b Y.
\]

For a fixed $[(E_0,T)]_{\sim_b}\in C_\BISP$, let $\Xfrak_T^\infty$ denote the set of bounded equivalence classes of top-irrep completions of $\Pi_T$. As before, the Banach--Mazur theorem shows that $\Xfrak_T^\infty$ is indeed a set.
\end{defn}

The second statement of Theorem~\ref{thm:top-irreps in the bottom stratum}, together with the preceding discussion of top-irreps with trivial kernel, yields the following classification.

\begin{thm}\label{thm:top-irreps associated with 0}
The top-irreps with trivial kernel are precisely the top-irrep completions of $\Pi_T$ as $[(E_0,T)]_{\sim_b}$ ranges over $C_\BISP$, namely,
\[
\left\{
\Pi_T^X
\;\middle|\;
[(E_0,T)]_{\sim_b}\in C_\BISP,\;
[X]_{\cong_b}\in\Xfrak_T^\infty
\right\}.
\]
Moreover, for two such representations,
\[
\Pi_T^X\cong_b\Pi_S^Y
\]
if and only if $X\cong_b Y$ in the sense of Definition~\ref{defn:bounded equivalence btw completions-infty}. In particular, bounded equivalence implies
\[
(E_0,T)\sim_b(F_0,S).
\]
\end{thm}

Let $[(E_0,T)]_{\sim_b} \in C_\BISP$ and consider the corresponding representation $\Pi_T$.
For every $1\leq p<\infty$, a concrete top-irrep completion of $\Pi_T$ is provided by the $\ell^p$-direct sum
\[
X^p:= \bigoplus_{n\in\Nbb} ^{\ell^p} E_n,
\qquad
\|(\xi_n)_{n\in\Nbb}\|_{X^p}
=
\left(\sum_{n\in\Nbb}\|\xi_n\|_{E_0}^p\right)^{1/p}.
\]
Indeed, $E$ is dense in $X^p$, each $E_n$ is closed, and the defining formulas immediately give
\[
\|A\|\leq 1,
\qquad
\|D\|\leq 1+|q|^2,
\qquad
\|B\|\leq |q|\|T^{-1}\|,
\qquad
\|C\|\leq \|T\|.
\]
Thus $\Pi_T$ extends to a representation on $X^p$ by bounded operators.

To verify topological irreducibility, let $M \subseteq X^p$ be a nonzero closed invariant subspace. Since $-q^{-1} B C = Q^2$ and hence
\[
\left\|(-q^{-1}BC)^k-P_{E_0}\right\|
=
|q|^{2k} \xrightarrow[k \to \infty]{} 0,
\]
the subspace $M$ is invariant under $P_{E_0}$. Choose a nonzero $\xi=(\xi_n)_{n\in\Nbb}\in M$ and an index $n$ such that $\xi_n\neq0$. Then
\[
0\neq P_{E_0}A^n\xi\in M\cap E_0.
\]
Moreover, $M\cap E_0$ is a closed subspace of $E_0$ invariant under both
\[
C|_{E_0}=T
\qquad\text{and}\qquad
B|_{E_0}=-qT^{-1}.
\]
The assumption $[(E_0,T)]_{\sim_b}\in C_\BISP$ therefore implies that $M\cap E_0 = E_0$. Hence,
\[
E_n = D^n(E_0) \subseteq D^n (M) \subseteq M
\qquad n\in\Nbb.
\]
By density, we conclude $M=X^p$.

Thus $\Pi_T^{X^p}$ is a faithful top-irrep for every $1\leq p<\infty$, so that
\[
[X^p]_{\cong_b}\in\Xfrak_T^\infty \neq \varnothing.
\]
In particular, if $E_0$ is a Hilbert space, then $X^2$ is a Hilbert space top-irrep completion of $\Pi_T$.

\subsubsection{Classification theorem}

Together, Theorems~\ref{thm:top-irreps in the top stratum}, \ref{thm:top-irreps associated with Pzeta}, and \ref{thm:top-irreps associated with 0} yield a complete classification of the top-irreps of $\Ocal$.

\begin{thm}\label{thm:classification of top-irreps}
For $P \in \Spec( \Ocal )$, denote by $\TopIrr_P (\Ocal)$ the set of bounded equivalence classes of top-irreps with kernel $P$. Then we have, for $\zeta \in \Cbb^\times$,
\begin{itemize}[leftmargin=10pt, itemindent=1em]
\item $ \TopIrr_{\mathfrak{m}^\zeta}(\Ocal) = \big\{\epsilon^\zeta \big\} $;
\item $ \TopIrr_{(b,c)} (\Ocal) = \big\{ \pi_T \mid [(X,T)]_{\sim_b}  \in C_\BISP \big\} $;
\item $\TopIrr_{P^\zeta}(\Ocal) = \big\{ \pi^X_{\zeta,\eta^{-1}}
\;\big|\;
[X]_{\cong_b} \in \Xfrak^1_{\zeta,\eta^{-1}} \big\}
\coprod
\big\{ \pi^X_{\zeta,-\eta^{-1}}
\;\big|\;
[X]_{\cong_b} \in \Xfrak^1_{\zeta,-\eta^{-1}} \big\}$ ($\zeta = \eta^2 $);
\item $\TopIrr_0 (\Ocal) = \left\{
\Pi_T^X
\;\middle|\;
[(E_0,T)]_{\sim_b}\in C_\BISP,\;
[X]_{\cong_b}\in\Xfrak_T^\infty
\right\}$.
\end{itemize}
In each case, the representations appearing on the right-hand sides are mutually inequivalent for distinct values of the indicated parameters.
\end{thm}

\begin{rmk}\label{rmk:classification of top-irreps}
Theorem~\ref{thm:classification of top-irreps} shows, in particular, that every top-irrep whose kernel belongs to $\Spec_{(w_0,w_0)}(\Ocal)$ arises as a suitable irreducible Banach space completion of one of the algebraic representations
\[
\pi^+_{\zeta,\pm\eta^{-1}} \text{ for some }
\zeta=\eta^2\in\Cbb^\times,
\quad
\text{or}
\quad
\Pi_T \text{ for some } [(E_0,T)]_{\sim_b}\in C_\BISP.
\]
For representations on Hilbert spaces, the classification reveals a precise connection with the Hilbert space BISP. Writing $\TopIrr^\Hilb_P(\Ocal)$ for the set of bounded equivalence classes of Hilbert space top-irreps with kernel $P$, we have
\[
C_\BISP^\Hilb=\varnothing
\quad\Longleftrightarrow\quad
\TopIrr^\Hilb_{(b,c)}(\Ocal)=\varnothing
\quad\Longleftrightarrow\quad
\TopIrr^\Hilb_0(\Ocal)=\varnothing.
\]
In particular, the existence of a faithful top-irrep of $\Ocal$ on a Hilbert space is equivalent to a negative answer to the Hilbert space BISP. Consequently, if the construction announced in \cite{ClaudeInvariantSubspace2026} is correct, both non-primitive prime ideals $(b,c)$ and $0$ occur as kernels of Hilbert space top-irreps.
\end{rmk}

\subsection{Appendix: Counterexamples}\label{sec:Appendix: Counterexamples}

In this subsection, we provide explicit counterexamples to certain assertions discussed in the main body of this section, primarily to justify the necessity of some of the assumptions imposed there. Some parts of this subsection were developed with the assistance of ChatGPT.

The following proposition illustrates the necessity of the topological irreducibility assumptions in Definitions~\ref{defn:completion-1} and~\ref{defn:completion of Pi_T}, even when the representations admit Hilbert space completions on which all representation operators extend boundedly.

\begin{prop}\label{prop:bounded extension need not be top-irreducible}
Each of the representations $\pi^+_{\zeta,\pm\eta^{-1}}$ on $\Dcal_0^+$ admits a Hilbert space completion to which every representation operator extends boundedly, but on which the resulting representation is not topologically irreducible.

Similarly, for every $[(E_0,T)]_{\sim_b}\in C_\BISP$, the representation $\Pi_T$ on $E=\bigoplus_{n\in\Nbb}E_n$ admits a Banach space completion $X$ to which every representation operator extends boundedly, but on which the resulting representation is not topologically irreducible. Moreover, for each $n\in\Nbb$, the canonical inclusion of $E_n$, endowed with the given norm of $E_0$, is a Banach space isomorphism onto its image in $X$.

In particular, bounded extendability alone does not guarantee the topological irreducibility required in Definitions~\ref{defn:completion-1} and~\ref{defn:completion of Pi_T}.
\end{prop}

\begin{proof}
We treat both cases simultaneously. Write
\[
(F,V,\rho)
=
(\Dcal_0^+,\Cbb,\pi^+_{\zeta,\pm\eta^{-1}})
\quad\text{or}\quad
(E,E_0,\Pi_T),
\]
and identify $F$ with the space of finitely supported $V$-valued sequences. In either case, $V$ is a Banach space, and in the former case it is a Hilbert space.

Choose $r$ such that $|q|<r<1$, and put
\[
s(\xi)=\sum_{n\in\Nbb}\xi_n,
\qquad
p_r(\xi)
=
\left(
\sum_{n\in\Nbb}r^{2n}\|\xi_n\|_V^2
\right)^{1/2},
\qquad \xi\in F.
\]
Equip $F$ with the norm
\begin{equation}\label{eq:non-top-irrep completion norm}
\|\xi\|^2=\|s(\xi)\|_V^2+p_r(\xi)^2,
\end{equation}
and let $X$ be the corresponding Banach space completion. Note that this norm is Hilbertian whenever $V$ is a Hilbert space, in which case $X$ is a Hilbert space.

Moreover, on the $n$-th summand of $F$, this norm is given by
\[
\|\xi\|=(1+r^{2n})^{1/2}\|\xi_n\|_V.
\]
Thus, in the case of $\Pi_T$, the canonical inclusion of each $E_n$ into $X$ is a Banach space isomorphism onto its image.

Define the Banach space
\[
\ell_r^2(V)
=
\left\{
(\xi_n)_{n\in\Nbb}\in V^{\Nbb}
\;\middle|\;
\sum_{n\in\Nbb}r^{2n}\|\xi_n\|_V^2<\infty
\right\},
\]
equipped with the norm $p_r$. The map
\[
J:F\longrightarrow V \oplus_2 \ell_r^2(V),
\qquad
J(\xi)=\bigl(s(\xi),\xi\bigr),
\]
is an isometry with dense range. Indeed, after approximating the second coordinate by a finitely supported sequence, any discrepancy in the first coordinate can be placed in an arbitrarily remote component, at an arbitrarily small cost in the weighted $\ell^2$-norm. Thus $J$ extends to an isometric isomorphism
\[
X\cong V\oplus_2\ell_r^2(V).
\]

We next verify bounded extendability. For simplicity, write $f\xi$ for $\rho(f)\xi$. Applying the Cauchy--Schwarz inequality to scalar sequences, we obtain
\begin{equation}\label{eq:Hilbert completion Cauchy Schwarz}
\sum_{n\in\Nbb}|q|^{jn}\|\xi_n\|_V
\leq
\left(
\sum_{n\in\Nbb}
\left(\frac{|q|^j}{r}\right)^{2n}
\right)^{1/2}
p_r(\xi),
\qquad j=1,2.
\end{equation}
Both series converge because $|q|<r<1$.

For two nonnegative functions $A,B$ on a set $\Omega$, we write $A\lesssim B$ if there exists a constant $\lambda>0$, independent of $\omega\in\Omega$, such that
\[
A(\omega)\leq \lambda B(\omega),
\qquad \omega\in\Omega.
\]
The defining shift formulas for $a$ and $d$ give
\[
p_r(a\xi)\leq r^{-1}p_r(\xi),
\qquad
p_r(d\xi)\lesssim p_r(\xi),
\]
as well as
\[
s(a\xi)-s(\xi)=-\xi_0,
\qquad
\|s(d\xi)-s(\xi)\|_V
\lesssim
\sum_{n\in\Nbb}|q|^{2n}\|\xi_n\|_V.
\]
Since $\|\xi_0\|_V\leq p_r(\xi)$, \eqref{eq:Hilbert completion Cauchy Schwarz} with $j=2$ therefore yields
\[
\|(a-1)\xi\|+\|(d-1)\xi\|
\lesssim p_r(\xi).
\]
Similarly, $b$ and $c$ act diagonally with coefficient operators of norm $O(|q|^n)$. In the case of $\Pi_T$, these are
\[
b|_{E_n}=-q^{n+1}T^{-1},
\qquad
c|_{E_n}=q^nT.
\]
Using \eqref{eq:Hilbert completion Cauchy Schwarz} with $j=1$, we obtain
\[
\|b\xi\|+\|c\xi\|\lesssim p_r(\xi).
\]
Consequently, there is a constant $C>0$ such that
\begin{equation}\label{eq:Hilbert completion key estimate}
\|(a-1)\xi\|
+\|(d-1)\xi\|
+\|b\xi\|
+\|c\xi\|
\leq Cp_r(\xi)
\leq C\|\xi\|
\end{equation}
for every $\xi\in F$.

It follows that $\rho(a),\rho(b),\rho(c)$, and $\rho(d)$ extend to bounded operators on $X$, and hence so does every $\rho(f)$ with $f\in\Ocal$. The defining relations continue to hold by density, so these extensions define a representation on $X$ by bounded operators. We retain the same notation for the extensions.

Under the identification $X\cong V\oplus_2\ell_r^2(V)$, the norm $p_r$ on $F$ extends continuously to a seminorm on $X$ given by
\[
p_r(v,\eta)=\|\eta\|_{\ell_r^2(V)}.
\]
By continuity, \eqref{eq:Hilbert completion key estimate} holds on all of $X$. Since $p_r$ vanishes on
\[
G:=V\oplus\{0\},
\]
we obtain
\[
a|_G=d|_G=\id_G,
\qquad
b|_G=c|_G=0.
\]
Thus $G$ is a nonzero proper closed invariant subspace of $X$, and the extended representation is not topologically irreducible.
\end{proof}

The following proposition establishes the claim made immediately after Theorem~\ref{thm:top-irreps associated with Pzeta} that, even when restricted to Hilbert space completions, each of the representations $\pi^+_{\zeta,\pm\eta^{-1}}$ admits continuum many mutually boundedly inequivalent top-irrep completions.

Recall that a \textit{Schauder basis} of a Banach space $X$ is a sequence $(e_n)_{n\in\Nbb} \subseteq X$ such that every $\xi\in X$ admits a unique norm-convergent expansion
\[
\xi=\sum_{n\in\Nbb}\lambda_n e_n \quad \text{for some } \lambda_n \in \Cbb.
\]
It is called \textit{normalized} if $\| e_n \| = 1$ for all $n \in \Nbb$.

\begin{prop}\label{prop:continuum of mutually inequivalent top-irreps}
For $-1<\theta<1$, let
\[
w_\theta(z)=c_\theta |1-z|^\theta,
\qquad z\in\Tbb,
\]
where $c_\theta>0$ is a constant such that
\[
\int_{\Tbb}w_\theta\,dm=1,
\]
where $m$ is the normalized Haar measure on $\Tbb$, and let
\[
\Hcal_\theta
:=
\overline{\Span_\Cbb\{z^n\mid n\in\Nbb\}}
\subseteq L^2(\Tbb,w_\theta\,dm).
\]
Then $\{e_n:=z^n \mid n\in\Nbb\}$ forms a normalized Schauder basis of $\Hcal_\theta$.

With respect to this basis, the formulas in \eqref{eq:model top-irrep} define a top-irrep
\[
\pi^\theta _{\zeta , \pm \eta^{-1}}:
\Ocal
\longrightarrow
\Bcal(\Hcal_\theta).
\]

Moreover, if $-1<\theta,\phi<1$ and $\theta\neq\phi$, then $\pi^\theta _{\zeta , \pm \eta^{-1}}$ and $\pi^\phi _{\zeta , \pm \eta^{-1}}$ are not boundedly equivalent.
\end{prop}

\begin{proof}
By \cite[Proposition~2.1]{KupinTreil2001}, $(e_n)_{n\in\Nbb}$ is a Schauder basis of $\Hcal_\theta$. Moreover,
\[
\|e_n\|_{\Hcal_\theta}^2
=
\int_{\Tbb}|z^n|^2w_\theta\,dm
=
1,
\]
so the basis is normalized.

Set $e_{-1}=0$ and define linear operators $L$, $R$, and $Q$ on $\Span_\Cbb \{e_n \mid n \in \Nbb\}$ by
\[
L e_n=e_{n-1},
\qquad
R e_n=e_{n+1}, \qquad Q e_n = q^n e_n,
\qquad n\in\Nbb.
\]
The operator $R$ is multiplication by $z$, which is an isometry on $L^2 ( \Tbb, w_\theta \, dm)$. If $P_0$ denotes the coordinate projection onto $\Cbb e_0$, then $L$ is multiplication by $\overline{z}$, which is an isometry on $L^2(\Tbb,w_\theta\,dm)$, precomposed with $I-P_0$. Hence $R $ and $ L$ extend to bounded operators on $\Hcal_\theta$. Moreover, since every scalar sequence of bounded variation defines a bounded diagonal multiplier with respect to a Schauder basis (see \cite[Corollary~1.2]{KupinTreil2001}), $Q$ also extends to a bounded operator on $\Hcal_\theta$.

Since the operators in \eqref{eq:model top-irrep} are linear combinations of monomials on $L$, $R$, and $Q$, they extend to bounded operators on $\Hcal_\theta$. The defining relations hold on the dense subspace $\Span_\Cbb\{e_n\mid n\in\Nbb\}$ and hence on all of $\Hcal_\theta$. Thus, $\pi_{\zeta,\pm\eta^{-1}}^+$ gives rise to a bounded representation
\[
\pi^\theta _{\zeta , \pm \eta^{-1}}:\Ocal\longrightarrow\Bcal(\Hcal_\theta).
\]

We next prove topological irreducibility. Let $0\neq M\subseteq\Hcal_\theta$ be a closed invariant subspace, and choose
\[
0\neq\xi=\sum_{n\in\Nbb}\lambda_n e_n\in M,
\qquad \lambda_n\in\Cbb,
\]
where the series converges in the norm topology of $\Hcal_\theta$. Let
\[
n_0=\min\{n\in\Nbb\mid\lambda_n\neq0\}.
\]
Since $\pi^\theta _{\zeta , \pm \eta^{-1}} (c) e_n = \pm \eta^{-1} q^n e_n $ for $n \in \Nbb$, we obtain
\[
(\pm \eta^{-1} q^{n_0} )^{-k} \pi^\theta _{\zeta , \pm \eta^{-1}}(c)^k\xi
=
\lambda_{n_0}e_{n_0}
+
\sum_{n_0<n\in\Nbb}q^{(n-n_0)k}\lambda_ne_n.
\]
The diagonal multiplier occurring in the second term has total variation at most $|q|^k / ( 1 -|q|^k )$. Hence, again by \cite[Corollary~1.2]{KupinTreil2001}, its operator norm tends to zero as $k\rightarrow\infty$. Therefore,
\[
\lambda_{n_0}e_{n_0}
=
\lim_{k\rightarrow\infty}
(\pm \eta^{-1} q^{n_0}) ^{-k}\pi^\theta _{\zeta , \pm \eta^{-1}}(c)^k\xi
\in M.
\]
Repeated application of $\pi^\theta _{\zeta , \pm \eta^{-1}}(a)$ gives $e_0\in M$, and repeated application of $\pi^\theta _{\zeta , \pm \eta^{-1}}(d)$ then gives $e_n\in M$ for every $n\in\Nbb$. Hence $M=\Hcal_\theta$.

Finally, we prove mutual inequivalence. Recall that for two positive functions $A,B$ on a set $\Omega$, we write $A\lesssim B$ if there exists a constant $\lambda>0$, independent of $\omega\in\Omega$, such that
\[
A(\omega)\leq \lambda B(\omega),
\qquad \omega\in\Omega.
\]
We write $A\asymp B$ if both $A\lesssim B$ and $B\lesssim A$ hold.

For each $N\in\Nbb$, put
\[
u_N=\sum_{n=0}^N e_n.
\]
Clearly,
\[
|u_N(z)|\leq N+1,
\qquad z\in\Tbb.
\]
Writing $z=e^{it}$ with $-\pi \leq t \leq \pi$, we have
\[
u_N(e^{it})
=
\sum_{n=0}^N e^{int}
=
e^{iNt/2}
\frac{\sin\bigl((N+1)t/2\bigr)}{\sin(t/2)}.
\]
Since $|\sin(t/2)|\asymp |t|$ for $|t|\leq\pi$, it follows that
\[
|u_N(e^{it})|
\lesssim
\min\{N+1,|t|^{-1}\},
\qquad
 -\pi\leq t\leq\pi.
\]
Moreover, if $|t|\leq (N+1)^{-1}$, then
\[
\left|\sin\bigl((N+1)t/2\bigr)\right|
\asymp
(N+1)|t|,
\]
and hence
\[
|u_N(e^{it})|
\gtrsim
N+1,
\qquad
|t|\leq\frac{1}{N+1}.
\]

On the other hand,
\[
|1-e^{it}|
=
2|\sin(t/2)|
\asymp
|t|,
\qquad
|t|\leq\pi,
\]
and therefore
\[
w_\theta(e^{it})
=
c_\theta|1-e^{it}|^\theta
\asymp
|t|^\theta,
\qquad
0<|t|\leq\pi.
\]
It follows that
\[
\|u_N\|_{\Hcal_\theta}^2
\asymp
\int_{-\pi}^{\pi}
|u_N(e^{it})|^2|t|^\theta\,dt
=
2\int_0^\pi
|u_N(e^{it})|^2t^\theta\,dt.
\]
Using the upper estimate above, splitting the integral at $(N+1)^{-1}$, and using $-1<\theta<1$, we obtain
\begin{align*}
\|u_N\|_{\Hcal_\theta}^2
\lesssim
(N+1)^2\int_0^{(N+1)^{-1}}t^\theta\,dt
+
\int_{(N+1)^{-1}}^\pi t^{\theta-2}\,dt \lesssim
(N+1)^{1-\theta}.
\end{align*}
Conversely, the lower estimate for $|u_N(e^{it})|$ gives
\[
\|u_N\|_{\Hcal_\theta}^2
\gtrsim
(N+1)^2\int_0^{(N+1)^{-1}}t^\theta\,dt
\gtrsim
(N+1)^{1-\theta}.
\]
Hence,
\begin{equation}\label{eq:weighted Dirichlet kernel estimate}
\|u_N\|_{\Hcal_\theta}^2
\asymp
(N+1)^{1-\theta}.
\end{equation}

Consequently, if $\theta\neq\phi$, then
\[
\frac{\|u_N\|_{\Hcal_\theta}}
     {\|u_N\|_{\Hcal_\phi}}
\asymp
(N+1)^{\frac{\phi-\theta}{2}},
\]
so the norms $\|\cdot\|_{\Hcal_\theta}$ and $\|\cdot\|_{\Hcal_\phi}$ are not uniformly equivalent on $\Span_\Cbb\{e_n\mid n\in\Nbb\}$. Thus, no bounded invertible operator $T:\Hcal_\theta\longrightarrow\Hcal_\phi$ can satisfy $Te_n=e_n$ for every $n\in\Nbb$. Therefore, by Proposition~\ref{prop:bounded equivalence btw completions-1},
\[
\pi^\theta _{\zeta , \pm \eta^{-1}} \not\cong_b \pi^\phi _{\zeta , \pm \eta^{-1}}.
\]
\end{proof}

\section{Algebraically and topologically irreducible representations}\label{sec:Algebraically and topologically irreducible representations}

In this section, we compare irreps and top-irreps of $\Ocal$. To avoid ambiguity, we henceforth use the term \emph{alg-irrep} for what we have previously called an \emph{irrep}.

Comparing Theorems~\ref{thm:classification of irreps of O(SLq(2,C))} and~\ref{thm:classification of top-irreps}, we observe that the only alg-irreps from the former classification that appear explicitly as models in the latter are
\[
\epsilon^\zeta\in\Irr_{\mathfrak{m}^\zeta}(\Ocal),
\qquad
\pi^+_{\zeta,\pm\eta^{-1}}\in\Irr_{P^\zeta}(\Ocal),
\qquad
\zeta=\eta^2\in\Cbb^\times.
\]
By contrast, the classification of top-irreps with kernels $(b,c)$ and $0$ is governed by the BISP, reflecting their essentially operator-theoretic origins.

This raises a natural question: are these canonical models the only alg-irreps that admit top-irrep completions?

Some cases can be settled immediately. First, since the maximal ideals $\mathfrak{m}^\zeta$ satisfy
\[
\Ocal/\mathfrak{m}^\zeta\cong\Cbb,
\]
the only alg-irrep in $\Irr_{\mathfrak{m}^\zeta}(\Ocal)$ and the only top-irrep in $\TopIrr_{\mathfrak{m}^\zeta}(\Ocal)$, up to equivalence, is the character $\epsilon^\zeta$. On the other hand, by Theorem~\ref{thm:no bdd repn for (w0, e)}, the alg-irreps in $\Irr_{P^\pm}(\Ocal)$ admit no Banach space completions on which the algebra action extends to bounded operators. Thus, in seeking further alg-irreps that admit top-irrep completions, we are led to consider those with kernels of the form $P^\zeta$.

Even within this family, certain alg-irreps can be ruled out. Indeed, the alg-irreps
\[
\pi_{\zeta,u},
\qquad
\pi^-_{\zeta,\pm\eta^{-1}}
\in\Irr_{P^\zeta}(\Ocal)
\]
admit no Banach space completions on which the algebra action extends to bounded operators, for the simple reason that the corresponding operators
\[
\pi_{\zeta,u}(c),
\qquad
\pi^-_{\zeta,\pm\eta^{-1}}(c)
\]
have eigenvalues of arbitrarily large modulus, precluding any bounded extension.

Nevertheless, the situation is more subtle than these obstructions might suggest. As we shall see below, certain torsion-free alg-irreps $M_Z^\zeta \in \Irr_{P^\zeta}(\Ocal)$ admit Hilbert space completions on which the action of $\Ocal$ extends to a top-irrep. This is particularly striking in view of Theorem~\ref{thm:top-irreps associated with Pzeta}, which reveals the strongly torsion-like nature of top-irreps with kernels of the form $P^\zeta$.

Thus, although the classification of top-irreps with kernels $P^\zeta$ can be expressed entirely in terms of top-irrep completions of the canonical models $\pi^+_{\zeta,\pm\eta^{-1}}$, these models do not exhaust the alg-irreps that admit top-irrep completions.

The examples in the following two propositions were originally constructed by ChatGPT. The author has subsequently verified their correctness and substantially revised and simplified their presentations and proofs, drawing on the classification results established independently by the author.

\begin{prop}\label{prop:bounded completion of a torsionfree module}
Let $f, h , x\in\Cbb(z)$ be given by
\[
f(z)=1-z^2,
\qquad
h(z)=-q\frac{z-q}{z},
\qquad
x(z)=\frac{f(qz)}{h(qz)}
=\frac{z(1-q^2z^2)}{q(1-z)}.
\]
Define linear operators on $\Cbb(z)$ by
\begin{align*}
(\rho(a)r)(z)&=x(z)r(qz),
&
(\rho(b)r)(z)&=-qzr(z),\\
(\rho(c)r)(z)&=zr(z),
&
(\rho(d)r)(z)&=h(z)r(q^{-1}z).
\end{align*}
These operators determine a representation
\[
\rho:\Ocal\longrightarrow\End_\Cbb(\Cbb(z))
\]
for which the cyclic submodule
\[
\Mcal:=\Ocal\cdot1\subseteq\Cbb(z)
\]
is a torsion-free simple module isomorphic to
\[
M^1_{Yz+(z-q)}\in\Irr_{P^1}(\Ocal).
\]
Here, the admissibility of $Z=Yz+z-q$ was verified in \eqref{eq:admissible element-1}.

Let $\pi:=\pi^{\ell^2(\Nbb)}_{1,1}$ be the top-irrep completion of $\pi^+_{1,1}$ on $\ell^2(\Nbb)$, given on its standard orthonormal basis $\{e_n\mid n\in\Nbb\}$ by
\begin{align*}
\pi(a)e_n&=e_{n-1},
&
\pi(b)e_n&=-q^{n+1}e_n,\\
\pi(c)e_n&=q^ne_n,
&
\pi(d)e_n&=(1-q^{2(n+1)})e_{n+1},
\end{align*}
where $e_{-1}=0$.
Then there exists an injective $\Ocal$-linear map
\[
\Phi:\Mcal\longrightarrow\ell^2(\Nbb)
\]
with dense range. Consequently, the torsion-free alg-irrep
$M^1_{Yz+(z-q)}$ admits a Hilbert space top-irrep
completion, namely $\pi$.
\end{prop}

\begin{proof}
By Proposition~\ref{prop:the primitive rings are q-GWAs}, the quotient
\[
A^1:=\Ocal/P^1,
\qquad
P^1=(b+qc),
\]
is isomorphic to the $q$-GWA generated by $X,Y,z$ subject to the relations
\[
YX=1-z^2,
\qquad
XY=1-q^2z^2,
\qquad
Xz=qzX,
\qquad
Yz=q^{-1}zY,
\]
under the correspondence
\[
a\longmapsto X,
\qquad
b\longmapsto-qz,
\qquad
c\longmapsto z,
\qquad
d\longmapsto Y.
\]
Hence, the first assertion follows from Corollary~\ref{cor:torsion free simple modules of localization rank 1}.

For the second assertion, first consider the subspace
\[
\mathcal{R}
:=
\Cbb[z,z^{-1}]+\Cbb[z](z-1)^{-1} \subseteq \Cbb(z).
\]
The defining formulas show that $\mathcal{R}$ contains $1$ and is invariant under $\rho(a),\rho(b),\rho(c)$, and $\rho(d)$. Indeed, the only additional identities needed beyond their actions on Laurent polynomials are
\[
\rho(a)\bigl((z-1)^{-1}\bigr)
=
\frac{z(1+qz)}{q(z-1)},
\qquad
\rho(d)\bigl((z-1)^{-1}\bigr)
=
-\frac{q^2}{z}.
\]
Consequently,
\[
\Mcal\subseteq\mathcal{R},
\qquad
\rho(d)\mathcal{R}\subseteq\Cbb[z,z^{-1}].
\]
In particular, every $r\in\Mcal$ has at most a simple pole at $z=1$ and is regular at $z=q^n$ for $n\geq1$, while $\rho(d)r$ is regular at $z=1$.

Define a linear functional $\ell_0:\Mcal\to\Cbb$ by
\[
\ell_0(r)
=
-\frac{q}{1-q^2}\operatorname{Res}_{z=1}r(z)
=
-\frac{q}{1-q^2}
\lim_{z\to1}(z-1)r(z), \qquad r \in \Mcal.
\]
Next, define a sequence $(\lambda_n)_{n\geq1} \subseteq \Cbb$ by
\[
\lambda_1=1,
\qquad
\lambda_{n+1}=x(q^n)\lambda_n
\quad(n\geq1).
\]
Explicitly,
\[
\lambda_n
=
q^{(n-1)(n-2)/2}
\prod_{j=1}^{n-1}
\frac{1-q^{2j+2}}{1-q^j}, \qquad 1 \leq n \in \Nbb
\]
Since
\[
\sum_{j = 1} ^\infty \left| \frac{1 - q^{2j+2}}{1 - q^j} - 1 \right| = \sum_{j=1} ^\infty \left| \frac{ q^j - q^{2j+2} }{ 1 - q^j } \right| \leq \sum_{j=1} ^\infty \frac{ 1 + |q|^3 }{ 1 - |q| } |q|^j < \infty,
\]
the product in the expression for $\lambda_n$ converges to a nonzero limit as $n\to\infty$. Hence,
\[
|\lambda_n|
\asymp
|q|^{(n-1)(n-2)/2}.
\]
On the other hand, for each rational function $r \in \Mcal$, there is an integer $m \geq 0$ such that
\[
|r(q^n)|=O(|q|^{-mn})
\qquad(n\to\infty).
\]
It follows that
\[
\Phi(r)
:=
\ell_0(r)e_0
+
\sum_{n=1}^{\infty}\lambda_n r(q^n)e_n,
\qquad r\in\Mcal,
\]
defines a linear map $\Phi:\Mcal\to\ell^2(\Nbb)$.

We claim that $\Phi$ intertwines $\rho$ and $\pi$. Since $\ell_0(zr)=\ell_0(r)$, we have
\[
\Phi(\rho(c)r)
=
\ell_0(r)e_0
+
\sum_{n=1}^{\infty}q^n\lambda_n r(q^n)e_n
=
\pi(c)\Phi(r).
\]
The intertwining relation for $b$ follows immediately from $ b = - qc$.

For $a$, note that $r$ is regular at $q$ and
\[
\operatorname{Res}_{z=1}x(z)
=
-\frac{1-q^2}{q}.
\]
Thus
\[
\ell_0(x\sigma(r))=r(q),
\]
where $\sigma$ is the automorphism of $\Cbb(z)$ determined by $z \mapsto qz$. Using the recurrence for $\lambda_n$, we obtain
\begin{align*}
\Phi(\rho(a)r)
&=
r(q)e_0
+
\sum_{n=1}^{\infty}
\lambda_n x(q^n)r(q^{n+1})e_n\\
&=
\lambda_1 r(q)e_0
+
\sum_{n=1}^{\infty}
\lambda_{n+1}r(q^{n+1})e_n\\
&=
\pi(a)\Phi(r).
\end{align*}

For $d$, the inclusion
$\rho(d)\mathcal{R}\subseteq\Cbb[z,z^{-1}]$ gives
\[
\ell_0(h\sigma^{-1}(r))=0.
\]
Moreover, the possible singularity of $h(z)r(q^{-1}z)$ at $z=q$ is removable, and the substitution $z = qw$ yields
\begin{align*}
\lim_{z \to q} h (z ) r (q^{-1}z)
= \lim_{w\to1} \left(-q\frac{w-1}{w}r(w)\right)
= -q\operatorname{Res}_{w=1}r(w)
= (1-q^2)\ell_0(r).
\end{align*}
For $n\geq2$, the recurrence also gives
\[
\lambda_n h(q^n)
=
\lambda_{n-1}x(q^{n-1})h(q^n)
= \lambda_{n-1} f(q^n)
=
(1-q^{2n})\lambda_{n-1}.
\]
Consequently,
\begin{align*}
\Phi(\rho(d)r)
&=
0 + \lambda_1 \lim_{z \to q}  h(z) r(q^{-1} z) e_1
+
\sum_{n=2}^{\infty}
\lambda_n h(q^n)r(q^{n-1})e_n\\
&=
(1-q^2)\ell_0(r)e_1
+
\sum_{n=2}^{\infty}
(1-q^{2n})\lambda_{n-1}r(q^{n-1})e_n\\
&=
\pi(d)\Phi(r).
\end{align*}
This proves that $\Phi$ is $\Ocal$-linear.

Since $\lambda_1=1$, we have $\Phi(1)\neq0$. The simplicity of $\Mcal$ therefore implies that $\Phi$ is injective. Furthermore, $\overline{\Phi(\Mcal)}$ is a nonzero closed $\pi(\Ocal)$-invariant subspace of $\ell^2(\Nbb)$. By the topological irreducibility of $\pi$,
\[
\overline{\Phi(\Mcal)}=\ell^2(\Nbb).
\]

Thus, the torsion-free alg-irrep $M^1_{Yz+(z-q)} \cong \Mcal$ admits the asserted Hilbert space top-irrep completion.
\end{proof}

In view of the preceding proposition, one might ask, conversely, whether every torsion-free alg-irrep admits a top-irrep completion. This is not the case: as the following proposition demonstrates, some torsion-free alg-irreps do not even admit Banach space completions on which the algebra action extends to bounded operators.

\begin{prop}\label{prop:no bounded completion of a torsionfree module}
Let $f,h,x\in\Cbb(z)$ be given by
\[
f(z)=1-z^2,
\qquad
h(z)=\frac{q}{z},
\qquad
x(z)=\frac{f(qz)}{h(qz)}
=z(1-q^2z^2).
\]
Define linear operators on $\Cbb(z)$ by
\begin{align*}
(\rho(a)r)(z)&=x(z)r(qz),
&
(\rho(b)r)(z)&=-qzr(z),\\
(\rho(c)r)(z)&=zr(z),
&
(\rho(d)r)(z)&=h(z)r(q^{-1}z).
\end{align*}
These operators determine a representation
\[
\rho:\Ocal\longrightarrow\End_\Cbb(\Cbb(z)),
\]
for which the cyclic submodule
\[
\Mcal:=\Ocal\cdot1=\Cbb[z,z^{-1}]
\]
is a torsion-free simple module isomorphic to
\[
M^1_{Yz-1}\in\Irr_{P^1}(\Ocal).
\]
Here, the admissibility of $Z=Yz-1$ was verified in \eqref{eq:admissible element-2}.

However, $\Mcal$ admits no Banach space completion on which the $\Ocal$-action extends to a representation by bounded operators, whether or not the extended representation is topologically irreducible.
\end{prop}

\begin{proof}
For every $n\in\Zbb$, we have
\begin{equation}\label{eq:Laurent module shift actions}
\rho(c)z^n=z^{n+1},
\qquad
\rho(d)z^n=q^{1-n}z^{n-1}.
\end{equation}
These identities, together with the actions of the other generators, show that
\[
\Ocal\cdot1=\Cbb[z,z^{-1}].
\]
The remaining assertions in the first statement follow from Corollary~\ref{cor:torsion free simple modules of localization rank 1}.

To prove the second statement, observe that
\begin{equation}\label{eq:Laurent module unbounded eigenvalues}
\rho(dc)z^n=q^{-n}z^n,
\qquad n\in\Zbb.
\end{equation}
Thus, in any completion of $\Mcal$, the operator $\rho(dc)$ has eigenvalues of arbitrarily large modulus as $n \rightarrow \infty$ and therefore cannot extend to a bounded operator, proving the assertion.
\end{proof}

The preceding examples raise a further question: can one characterize precisely which torsion-free alg-irreps with kernels of the form $P^\zeta$ admit top-irrep completions? The concrete realizations in Theorem~\ref{thm:concrete realization of torsion free modules} suggest that such a characterization can be formulated in terms of the rational functions $\ell_j$ appearing there. However, developing a sharp criterion would require substantial additional analysis and take us beyond the principal aim of this paper, namely, the classification of alg-irreps and top-irreps of $\Ocal$. We therefore do not pursue this question here.

\section*{Acknowledgements}

This work was developed in parallel with my recent joint work with Christian Voigt \cite{LeeVoigt2026}. Christian read an early draft outlining the basic ideas of this paper and offered invaluable suggestions that helped shape the direction of the work from its outset. Beyond mathematics, he provided generous support as I was settling into my new life in Glasgow and taking up my postdoctoral position with him. His unwavering support, both in mathematics and in life, means more to me than words can express. I would like to express my deep gratitude to him.

The results of this paper were first presented in a research talk to Robert Yuncken, who subsequently devoted considerable time to reflecting on them and suggested several promising directions for further development of this work, which I look forward to pursuing in future research. He also proposed ways to strengthen the classification of topologically irreducible representations. I am deeply grateful to him for his time, inspiring suggestions, and generous help in bringing this manuscript to completion.

My special thanks go to my good friend Oussama Hamza, who has continually encouraged and supported me throughout the preparation of this manuscript and kindly provided me with an opportunity to share this work with an international audience of group theorists.

My heartfelt thanks also go to my beloved wife, Yeeun Park, for her love, patience, and selflessness, and for the many sacrifices she has made to allow me to devote myself to research. Without her constant care and support in every aspect of my life, this work could not have been completed so soon.

Above all, I give my highest thanks to my Lord and Saviour, Jesus Christ. I stand in awe of the immeasurable grace He has bestowed upon someone as small and undeserving as I am. The kindness, generosity, and support I have received from all those mentioned above are, to me, manifestations of His unmerited favour, far beyond anything I could ever have imagined. To Him alone be all the glory.

\section*{Funding}

Most of the main results of this paper were obtained while the author was a postdoctoral researcher at the Institute for Advanced Study in Mathematics, Harbin Institute of Technology, with support from the National Natural Science Foundation of China (Grant Nos.~12371138 and W2441002).

The manuscript was largely written during his subsequent postdoctoral appointment at the Research Institute of Mathematics, Seoul National University, where he was supported by the National Research Foundation of Korea (NRF) through grants funded by the Korean government (MSIT) (Grant Nos.~RS-2025-00561391 and RS-2022-NR069971).

The work was completed shortly after the author took up a Mathematical Sciences Postdoctoral Fellowship at the School of Mathematics and Statistics, University of Glasgow, supported by the Engineering and Physical Sciences Research Council (EPSRC) [grant number UKRI4975].

For the purpose of open access, the author has applied a Creative Commons Attribution (CC BY) licence to any Author Accepted Manuscript version arising from this submission.

\section*{Data availability}

No data were generated or analysed in this study.

\printbibliography

\end{document}